\documentclass[11pt,a4paper,leqno]{article}
\usepackage[T1]{fontenc}
\usepackage{lmodern}
\usepackage[hmargin=25mm,vmargin=27mm]{geometry}
\usepackage{amsmath,amssymb,amsthm}
\usepackage{microtype}
\usepackage{booktabs,graphicx,placeins,needspace}
\usepackage{algorithm,algpseudocode}
\usepackage{enumitem}
\usepackage{xcolor}
\definecolor{linkblue}{HTML}{174D78}
\usepackage[colorlinks=true,allcolors=linkblue,bookmarksnumbered=true]{hyperref}
\usepackage[capitalise,nameinlink,noabbrev]{cleveref}
\crefname{section}{section}{sections}
\crefname{subsection}{subsection}{subsections}
\setlist[enumerate]{leftmargin=2em,itemsep=2pt,parsep=0pt,topsep=4pt}
\numberwithin{equation}{section}
\numberwithin{algorithm}{section}
\newtheorem{theorem}{Theorem}[section]
\newtheorem{lemma}[theorem]{Lemma}
\newtheorem{proposition}[theorem]{Proposition}
\newtheorem{corollary}[theorem]{Corollary}
\theoremstyle{definition}
\newtheorem{definition}[theorem]{Definition}
\newtheorem{example}[theorem]{Example}
\newtheorem{remark}[theorem]{Remark}
\crefname{algorithm}{Algorithm}{Algorithms}
\crefname{lemma}{Lemma}{Lemmas}
\crefname{proposition}{Proposition}{Propositions}
\crefname{theorem}{Theorem}{Theorems}
\crefname{figure}{Figure}{Figures}
\crefname{table}{Table}{Tables}
\newcommand{\R}{\mathbb R}
\newcommand{\Sp}{\mathbb S^p}
\newcommand{\Kp}{\mathbb S^p_+}
\newcommand{\cJ}{\mathcal J}
\newcommand{\cT}{\mathcal T}
\newcommand{\cU}{\mathcal U}
\newcommand{\cV}{\mathcal V}
\newcommand{\cW}{\mathcal W}
\newcommand{\cP}{\mathcal P}
\newcommand{\cQ}{\mathcal Q}
\newcommand{\cZ}{\mathcal Z}
\newcommand{\eps}{\varepsilon}
\DeclareMathOperator{\supp}{supp}
\DeclareMathOperator{\Diag}{Diag}
\DeclareMathOperator{\lin}{lin}
\DeclareMathOperator{\aff}{aff}
\DeclareMathOperator{\svec}{svec}
\DeclareMathOperator{\tr}{tr}
\newcommand{\sci}[2]{\ensuremath{#1\mathrm{e}{#2}}}

\title{\fontsize{15.4}{19.5}\selectfont\bfseries A semismooth Newton method with spectral correction\\
for sparse nonlinear semidefinite programming}
\author{Hongjie Lin%
\and Ziyan Luo\thanks{Corresponding author.}%
\and Shenglong Zhou}
\date{}
\hypersetup{
  pdftitle={A semismooth Newton method with spectral correction for sparse nonlinear semidefinite programming},
  pdfauthor={Hongjie Lin, Ziyan Luo, and Shenglong Zhou},
  pdfkeywords={cardinality constraint, nonlinear semidefinite programming, semismooth Newton method, spectral correction, constraint nondegeneracy}
}

\begin{document}
\maketitle

\begin{abstract}
We develop a semismooth Newton method with spectral correction for sparse
nonlinear semidefinite programs. When the sparsity budget is slack, the same
projected vector can correspond to several index sets, each defining a
different Newton system. The method solves only one such system per
iteration. We show that a primal--dual pair satisfies strong
$\tau$-Lagrangian stationarity if and only if it solves the Lagrangian
equations for every index set admissible at that pair. We choose a
generalized derivative of the positive semidefinite projector that vanishes
on the zero-eigenspace block. Only the resulting element of each system's
Bouligand Jacobian needs to be nonsingular. Under restricted constraint
nondegeneracy on the support, a restricted weak second-order condition
ensures that all these selected elements are nonsingular at the common zero.
At a local minimizer satisfying the same nondegeneracy assumption, this
second-order condition is also necessary. Spectral correction can change the
ordering used in hard thresholding, so we apply it before selecting the
indices. For a fixed positive correction radius below the spectral gap at the
solution, the two restricted conditions yield a uniform bound on the inverses
of the selected Newton matrices at nearby corrected points. With zero
stopping tolerance, the corrected iterates converge locally Q-superlinearly
for any sequence of admissible index sets. Convergence is Q-quadratic if the
second derivatives are locally Lipschitz and the forcing exponent is one.
Numerical experiments examine the effect of spectral correction and compare
the method with existing solvers on sparse matrix approximation and sensor
activation problems.
\end{abstract}

{\small
\par
}

\section{Introduction}\label{sec:intro}
We consider the following sparse nonlinear semidefinite program (SNLSDP)
\begin{equation}\label{prob:SNLSDP}
 \min_{x\in\Omega}\ f(x)
 \quad\text{subject to}\quad h(x)=0,\quad g(x)\succeq0,\quad \|x\|_0\le s,
\end{equation}
where $\Omega\subseteq\R^N$ is open and convex. The $C^2$ maps $f,h,g$
take values in $\R,\R^m,\Sp$, respectively. Here $\Sp$ is the space of
real symmetric matrices of order $p$ and $\Kp$ its positive semidefinite
(PSD) cone. We take $s\in\{1,\ldots,N-1\}$ and write $\|x\|_0$ for the
number of nonzero entries of $x$. In \cref{ex:modal_sensor}, $s$ limits
the number of active sensors and $g(x)\succeq0$ bounds the information
matrix from below (see also~\cite{joshi2009sensor}).

In best subset selection and signal recovery
\cite{bertsimas2016subset,blumensath2009iterative}, one can encourage
sparsity with an $\ell_1$ penalty or impose a budget directly
\cite{tillmann2021survey}. Even sparse least squares is NP-hard when
$s$ is part of the input \cite{natarajan1995sparse}. Mixed-integer
methods can nevertheless certify global optimality in best subset
selection \cite{bertsimas2016subset}.

When the budget is slack, other constraints can still restrict the support.
For smooth side constraints, Kanzow et~al.~\cite{kanzow2021alm,kanzow2021seq}
studied sequential optimality conditions and an augmented Lagrangian
method. For sparse cone programs, Pan et~al.~\cite{pan2017restricted}
derived optimality conditions under a restricted Robinson constraint
qualification.

The sparsity set is a union of coordinate subspaces. Hard thresholding
projects onto it by keeping $s$ entries of largest magnitude, breaking
ties arbitrarily~\cite{beck2013sparsity,blumensath2009iterative}.
Newton hard-thresholding pursuit takes a Newton step on the selected
coordinates~\cite{zhou2021global}. For sparse problems with smooth
equality constraints, Zhao et~al.~\cite{zhao2022lagrange} characterized
strong Lagrangian stationarity by a common zero of the smooth systems
for all admissible index sets. Li, Zhou, and Luo~\cite{li2026sparse}
obtained an analogous characterization of $P$-stationarity for sparse
quadratically constrained quadratic programs using nonsmooth equations.
Their local inverse bound is uniform over all admissible sets and all
elements of the corresponding Clarke generalized Jacobians.

Dropping $\|x\|_0\le s$ gives a nonlinear semidefinite program (NLSDP).
For affine $g$, $g(x)\succeq0$ is a linear matrix
inequality, as in control, statistics, and combinatorial optimization
\cite{vandenberghe1996semidefinite}. In structural design, $g$ may be
nonlinear \cite{yamashita2015survey}. For $p\ge2$, the curvature of
the nonpolyhedral cone $\Kp$ can enter second-order conditions even
for affine $g$ \cite{bonnans2013perturbation,mehlitz2024sosc,sun2006strong}.
Bao et~al.~\cite{bao2026stratification} studied regularity of the
NLSDP optimality system via spectral stratification.

In \eqref{prob:SNLSDP}, even a fixed index set need not determine the
Newton matrix.
Strong semismoothness of the projector $\Pi_+$ onto $\Kp$
\cite{sun2002semismooth} permits a Newton linearization of the
complementarity equation \cite{qi1993convergence,qi1993nonsmooth,zhao2010newton}.
At a matrix with a zero eigenvalue, $\Pi_+$ admits several generalized
derivatives. Classical convergence results often require every element
of the Bouligand or Clarke generalized Jacobian to be nonsingular.
For NLSDP, Feng, Ding, and Li~\cite{feng2025quadratically} obtained
local quadratic convergence using spectral correction and a single
nonsingular Bouligand element.

Fixing unselected coordinates at zero can destroy constraint
nondegeneracy (Example~\ref{ex:feng_sparse}). A full-space
second-order test may include directions that violate the sparsity
constraint. Can a single choice of generalized derivative of $\Pi_+$
yield a nonsingular Newton matrix for every admissible index set?

Let $Z=(x,\eps,W)$ and define the Lagrangian
\begin{equation}\label{eq:Lagrangian}
 L(Z)=f(x)+\langle\eps,h(x)\rangle+\langle W,g(x)\rangle.
\end{equation}
For $\tau>0$, call $T$ admissible at $Z$ if it indexes $s$ entries
of $x-\tau\nabla_x L(Z)$ of largest magnitude. Keeping these entries
and setting the others to zero gives $x$ if and only if
$[\nabla_x L(Z)]_T=0$ and $x_{T^c}=0$. Together with $h(x)=0$ and
PSD complementarity, these conditions give the Lagrangian equations
\begin{equation}\label{eq:Lagrangian_Eq}
 F(Z;T):=\big([\nabla_x L(Z)]_T,\ x_{T^c},\ h(x),\ \Pi_+(g(x)+W)-g(x)\big)=0 .
\end{equation}
If $\|x\|_0=s-1$ and $\nabla_x L(Z)=0$, any zero coordinate $i$ can
complete the support. Selecting $i$ replaces $x_i=0$ by
$[\nabla_x L(Z)]_i=0$ without changing the projection $x$.

We show in \cref{sec:stat} that $Z^*=(x^*,\eps^*,W^*)$ is a strong
$\tau$-Lagrangian stationary pair if and only if it solves
\eqref{eq:Lagrangian_Eq} for every $T$ admissible at $Z^*$. These sets
are then the completions of $\Gamma^*=\supp(x^*)$ to $s$ indices. Even at
a strict local minimizer satisfying the restricted Robinson constraint
qualification, two completions can have disjoint multiplier sets.
We impose restricted constraint nondegeneracy (RCN) on $\Gamma^*$,
where all completions share the same stationarity equations.
At a local minimizer, RCN gives a unique common multiplier pair and
hence strong $\tau$-Lagrangian stationarity for all sufficiently small
$\tau>0$.
If $f$ is convex, $h$ affine, and $g$ concave in the Loewner order,
strong stationarity implies local optimality and, for $|\Gamma^*|<s$,
global optimality.

The nonsingularity analysis in \cref{sec:nonsing} requires no convexity.
At a common zero $Z^*$ we use the generalized derivative of $\Pi_+$ at $g(x^*)+W^*$
that vanishes on the zero-eigenspace block~\cite{feng2025quadratically}.
This selects one element of the Bouligand Jacobian of $F(\cdot;T)$
per completion $T$. The restricted weak second-order condition
(RW-SOC) tests curvature along weak directions from all completions.
Under RCN on $\Gamma^*$, RW-SOC suffices for simultaneous nonsingularity
of the selected matrices and is also necessary at a local minimizer.
In Example~\ref{ex:selected_vs_all}, both $T_4$ and $T_5$ give nonsingular
matrices. Using the identity on the same block makes only the matrix
for $T_5$ singular.

We solve one Newton system per iteration. Its index set may change,
as in $0/1$-loss minimization~\cite{zhou2021smoothing}. By \cref{lem:T_subset},
every $T$ admissible sufficiently near $Z^*$ is admissible at $Z^*$,
so $F(Z^*;T)=0$.

Nonsingularity at $Z^*$ need not give a uniform inverse bound, even
for fixed $T$. In Example~\ref{ex:spectral_correction}, spectral correction
leaves the choice $T=T_5$ unchanged. Along the uncorrected path,
$g(x)+W=\Diag(1,t,-1)$ and the Newton matrices approach the singular
matrix in Example~\ref{ex:selected_vs_all} as $t\downarrow0$. Following
Feng et~al.~\cite{feng2025quadratically}, we adjust $W$ to set the
eigenvalues of $g(x)+W$ in $[-r,r]$ to zero. In general, this update
can change which entries of $x-\tau\nabla_x L(Z)$ have the largest
magnitudes. Our Lagrange semismooth Newton method with correction
(LSNC) therefore selects $T$ after updating $W$.

Fix $r>0$ below the spectral gap of $g(x^*)+W^*$. Correction then
restores its inertia near $Z^*$. Under RCN and RW-SOC, we prove in
\cref{sec:lsnc} a uniform inverse bound for the selected Newton matrices
at nearby corrected points over all admissible sets.
With zero stopping tolerance, the corrected iterates converge locally
Q-superlinearly to $Z^*$ for any admissible choices of $T$. For locally
Lipschitz second derivatives, the order is at least $1+\mu$, where
$\mu\in(0,1]$ is the forcing exponent. In particular, $\mu=1$ gives
Q-quadratic convergence. With blockwise correction, the rates extend
to finite products of PSD cones and to budgets on a subset of the
variables.
\Cref{sec:experiments} studies spectral correction, sparsity budgets,
and initialization from continuous relaxations.

\section{Stationarity and Lagrangian equations}\label{sec:stat}
On $\cZ=\Omega\times\R^m\times\Sp$ the Euclidean and trace inner
products induce the product norm. We write $D\Phi$ for the derivative of
$\Phi$ and $(D\Phi)^*$ for its adjoint. For $J\subseteq[N]:=\{1,\ldots,N\}$,
set $J^c=[N]\setminus J$ and let $\mathsf P_J$ project orthogonally onto
$\R_J^N=\{x:x_{J^c}=0\}$. Define
\[
 \cJ_s=\{J\subseteq[N]:|J|=s\},\qquad
 \cJ_s(x)=\{J\in\cJ_s:\supp(x)\subseteq J\}.
\]
The identity $S=\{x\in\R^N:\|x\|_0\le s\}=\bigcup_{J\in\cJ_s}\R_J^N$
gives a disjunctive formulation of \eqref{prob:SNLSDP}
\cite{flegel2007optimality}. Each $J\in\cJ_s(x)$ is a completion of $\supp(x)$, allowing equality.

\subsection{Strong \texorpdfstring{$\tau$}{tau}-Lagrangian stationarity}
For $Z\in\cZ$ and $\tau>0$, put $u(Z)=x-\tau \nabla_x L(Z)$ and define
\begin{equation}\label{eq:cal_T}
 \cT(Z;\tau)=
 \{T\in\cJ_s:\ |u_i(Z)|\ge |u_j(Z)|\ \text{for all }i\in T,\ j\in T^c\}.
\end{equation}
For each $T\in\cJ_s$, \eqref{eq:Lagrangian_Eq} defines $F(\cdot;T)$ on $\cZ$.
We call $T$ admissible at $Z$ if $T\in\cT(Z;\tau)$.
Since $\operatorname{dist}(u,\R_T^N)=\|u_{T^c}\|$, the metric projection
$\Pi_S(u)=\arg\min_{y\in S}\|u-y\|$ satisfies
$\Pi_S(u(Z))=\{\mathsf P_Tu(Z):T\in\cT(Z;\tau)\}$, including all ties
\cite{zhou2021global}.

We extend the stationarity notion of \cite{zhao2022lagrange} to semidefinite constraints.

\begin{definition}\label{def:strong_stationarity}
Given $x^*\in\R^N$ and $\tau>0$, we call $x^*$ a \emph{strong
$\tau$-Lagrangian stationary point} if there exists $Z^*=(x^*,\eps^*,W^*)\in\cZ$
satisfying
\begin{equation}\label{eq:strong_stat_sys}
 \begin{cases}
 \Pi_S\bigl(x^*-\tau\nabla_x L(x^*,\eps^*,W^*)\bigr)=\{x^*\},\\
 h(x^*)=0,\\
 \Pi_+\bigl(g(x^*)+W^*\bigr)-g(x^*)=0.
 \end{cases}
\end{equation}
We denote the set of all such multiplier pairs $(\eps^*,W^*)$ by $\Lambda_\tau(x^*)$.
\end{definition}

\Needspace{5\baselineskip}
\begin{lemma}\label{lem:strong_stat_equiv}
Let $Z^*=(x^*,\eps^*,W^*)\in\cZ$, $\tau>0$ and $\Gamma^*=\supp(x^*)$.
Then $x^*$ is strongly $\tau$-Lagrangian stationary with multipliers
$(\eps^*,W^*)$ if and only if
\begin{equation}\label{eq:stat_equiv_cond}
\begin{gathered}
 x^*\in S,\quad h(x^*)=0,\quad g(x^*)\succeq0,\quad W^*\in N_{\Kp}(g(x^*)),\\
\begin{cases}
 [\nabla_x L(Z^*)]_{\Gamma^*}=0,\quad
 \tau\|[\nabla_x L(Z^*)]_{(\Gamma^*)^c}\|_\infty<\min_{i\in\Gamma^*}|x_i^*|,
       &|\Gamma^*|=s,\\
 \nabla_x L(Z^*)=0, &|\Gamma^*|<s .
\end{cases}
\end{gathered}
\end{equation}
\end{lemma}
\begin{proof}
The last equation in \eqref{eq:strong_stat_sys} is equivalent to the normal
cone condition, i.e., $g(x^*)\succeq0$, $W^*\preceq0$ and $\langle W^*,g(x^*)\rangle=0$.
The first gives $x^*\in S$ and $[\nabla_x L(Z^*)]_{\Gamma^*}=0$ since
projection preserves the entries on $\Gamma^*$. If $|\Gamma^*|=s$, a tie
at the cutoff would give a second projection, hence the strict gap.
If $|\Gamma^*|<s$, keeping a nonzero outside entry would reduce the distance,
so $\nabla_x L(Z^*)=0$. Conversely, the gap selects exactly the nonzero entries of $x^*$
in the first case. In the second we project $x^*$ itself.
\end{proof}

If \eqref{eq:strong_stat_sys} holds and $|\Gamma^*|<s$, several admissible sets yield the same projection $x^*$.
We therefore consider the Lagrangian equations \eqref{eq:Lagrangian_Eq} for every admissible $T$.

\begin{theorem}[Characterization by Lagrangian equations]\label{thm:stat_eq_equivalence}
For $Z^*\in\cZ$ and $\tau>0$, strong $\tau$-Lagrangian stationarity
with the given multipliers is equivalent to
\begin{equation}\label{eq:common}
 F(Z^*;T)=0\quad\text{for every }T\in\cT(Z^*;\tau).
\end{equation}
In this case $\cT(Z^*;\tau)=\cJ_s(x^*)$.
\end{theorem}
\begin{proof}
The first two blocks vanish if and only if
$[\nabla_x L(Z^*)]_T=0$ and $x^*_{T^c}=0$, or equivalently
$\mathsf P_T(x^*-\tau\nabla_x L(Z^*))=x^*$. Requiring this for every
admissible $T$ gives the first equation in \eqref{eq:strong_stat_sys}.
The last two blocks of \eqref{eq:Lagrangian_Eq} give the other two equations.
By \cref{lem:strong_stat_equiv}, the gap is strict if $|\Gamma^*|=s$ and
$\nabla_x L(Z^*)=0$ otherwise. Thus the admissible sets are exactly
the completions of $\Gamma^*$.
\end{proof}

The quantifier in \eqref{eq:common} matters. Take $s=\tau=1$, $x^*=(1,0)$,
$f(x)=-x_2$, $g\equiv1$, $W^*=0$ and no equalities. Then $x^*-\tau\nabla f(x^*)=(1,1)$,
so both $\{1\}$ and $\{2\}$ are admissible, but only $T=\{1\}$ gives zero residual.

\subsection{Multipliers and optimality}\label{sec:mult}
By \cref{thm:stat_eq_equivalence}, strong stationarity requires a common
multiplier pair for all support completions. A local minimizer $x^*$
remains locally optimal on each completion. However, the multiplier
sets of the corresponding subproblems may have an empty intersection
even when each is nonempty.

To characterize this intersection, we first compute the normal cone to
$S$ at $x^*$. Since $S$ is a finite union of coordinate subspaces,
a sufficiently small ball about $x^*$ meets only those containing $x^*$.
Thus the Bouligand tangent cone and its polar, the Fr\'echet normal cone, are \cite{pan2017restricted,rockafellar1998variational}
\begin{equation}\label{eq:tangent}
 T_S(x^*)=\bigcup_{T\in\cJ_s(x^*)}\R_T^N,\qquad
 \widehat N_S(x^*)=
 \begin{cases}
 \R_{(\Gamma^*)^c}^N,&|\Gamma^*|=s,\\
 \{0\},&|\Gamma^*|<s.
 \end{cases}
\end{equation}
In the second case the union contains every coordinate axis.
At a feasible $x^*$, the Fr\'echet multiplier set is
\[
 \Lambda^B(x^*)=\{(\eps,W): W\in N_{\Kp}(g(x^*)),\
              -\nabla_x L(x^*,\eps,W)\in\widehat N_S(x^*)\}.
\]
For $\Gamma^*\subseteq J\subseteq[N]$, let $\mathcal M_J$ be the
multiplier set of the continuous problem restricted to $\R_J^N$ at
$x^*$. In other words, $(\eps,W)\in\mathcal M_J$ if
$W\in N_{\Kp}(g(x^*))$ and $[\nabla_x L(x^*,\eps,W)]_J=0$. By
\cref{lem:strong_stat_equiv} and \eqref{eq:tangent},
\begin{equation}\label{eq:mult_intersection}
 \Lambda_\tau(x^*)\subseteq\Lambda^B(x^*)=
 \bigcap_{T\in\cJ_s(x^*)}\mathcal M_T
 \subseteq\mathcal M_{\Gamma^*}.
\end{equation}
Indeed, if $|\Gamma^*|<s$, every coordinate belongs to some completion.

Even if each completion has a unique multiplier pair, the pairs may
differ. Since every completion $T$ contains $\Gamma^*$, we have
$\mathcal M_T\subseteq\mathcal M_{\Gamma^*}$. If the stationarity
equations on $\Gamma^*$ and the normal cone condition determine a
unique pair, every nonempty $\mathcal M_T$ must consist of that pair.
We therefore consider constraint qualifications on $\R_{\Gamma^*}^N$
as in~\cite{pan2017restricted}. RCN requires no prior choice of multiplier.
At a local minimizer, it ensures that $\mathcal M_{\Gamma^*}$ is a singleton
and every $\mathcal M_T$ is nonempty (\cref{lem:first_order_necessary}(ii)).

At a feasible $x^*$ write $D=Dh(x^*)$,
$B=Dg(x^*)$ and $G^*=g(x^*)$.

\begin{definition}\label{def:RCN}
Restricted constraint nondegeneracy (RCN) holds at $x^*$ with
$\Gamma^*=\supp(x^*)$ if
\begin{equation}\label{eq:range}
 \{(Dh(x^*)d,Dg(x^*)d):d\in\R_{\Gamma^*}^N\}
 +\{0\}\times\lin T_{\Kp}(g(x^*))=\R^m\times\Sp.
\end{equation}
Fix $W^*\in N_{\Kp}(G^*)$. The largest subspace of the tangent cone
$T_{\Kp}(G^*)$ and the critical cone $K_*=T_{\Kp}(G^*)\cap(W^*)^\perp$
have the following representations \cite{bonnans2013perturbation}
\[
\begin{aligned}
 \lin T_{\Kp}(g(x^*))
   &=\{Y\in\Sp:v^\top Yv=0\ \ \forall v\in\ker g(x^*)\},\\
 K_*&=\{Y\in\Sp:\langle W^*,Y\rangle=0,\ 
          v^\top Yv\ge0\ \ \forall v\in\ker g(x^*)\}.
\end{aligned}
\]
Replacing this subspace in \eqref{eq:range} by $T_{\Kp}(G^*)$ gives
the restricted Robinson constraint qualification (RRCQ). Replacing it
by $K_*$ gives its strict version (RSRCQ) at $W^*$.
At $x^*=0$, all three conditions use $\R_{\Gamma^*}^N=\{0\}$.
\end{definition}

Since $\lin T_{\Kp}(G^*)\subseteq K_*\subseteq T_{\Kp}(G^*)$, RCN implies
RSRCQ, which implies RRCQ. Each implies its full-space counterpart
(CN, SRCQ and RCQ, respectively), obtained by replacing
$\R_{\Gamma^*}^N$ by $\R^N$. The equivalent interior form of RRCQ
\cite{bonnans2013perturbation,pan2017restricted} is
\[
 0\in\operatorname{int}\big(\{(Dd,G^*+Bd):d\in\R_{\Gamma^*}^N\}
                         -\{0\}\times\Kp\big).
\]
For $x^*\ne0$, the strict condition in
\cite[Definition~3.1]{pan2017restricted} replaces $\Kp$ here by
$K_0=\{Y\succeq0:\langle W^*,Y-G^*\rangle=0\}$. Taking conic hulls
and using $\operatorname{cone}(K_0-G^*)\subseteq K_*$ shows that
this condition implies our RSRCQ.

\begin{proposition}[First-order necessary optimality condition]\label{lem:first_order_necessary}
Let $x^*$ be feasible. For each multiplier pair $(\eps^*,W^*)$ below,
set $Z^*=(x^*,\eps^*,W^*)$ and define
\begin{equation}\label{eq:tau_hat}
 \widehat\tau=
 \begin{cases}
 \displaystyle\frac{\min_{i\in\Gamma^*}|x_i^*|}{\|[\nabla_x L(Z^*)]_{(\Gamma^*)^c}\|_\infty},
 &|\Gamma^*|=s,\ [\nabla_x L(Z^*)]_{(\Gamma^*)^c}\ne0,\\
 +\infty,&\text{otherwise}.
 \end{cases}
\end{equation}
\begin{enumerate}
\item[(i)] Let $(\eps^*,W^*)\in\Lambda^B(x^*)$. For every $0<\tau<\widehat\tau$,
we have $(\eps^*,W^*)\in\Lambda_\tau(x^*)$ and, if RSRCQ holds at this pair,
$\Lambda_\tau(x^*)=\Lambda^B(x^*)=\{(\eps^*,W^*)\}$.
\item[(ii)] Suppose $x^*$ is a local minimizer. Under RCN, all completions
share a unique multiplier pair $(\eps^*,W^*)$, and $x^*$ is strongly
$\tau$-Lagrangian stationary with this pair for every $0<\tau<\widehat\tau$.
The same conclusions hold if RCN is replaced by RSRCQ at some
$(\eps^*,W^*)\in\mathcal M_{\Gamma^*}$.
\end{enumerate}
\end{proposition}
\begin{proof}
\emph{Part (i).} For a Fr\'echet multiplier, \eqref{eq:tangent} gives
$\nabla_x L(Z^*)=0$ if $|\Gamma^*|<s$ and
$[\nabla_x L(Z^*)]_{\Gamma^*}=0$ if $|\Gamma^*|=s$.
For $|\Gamma^*|=s$, the remaining condition in \eqref{eq:stat_equiv_cond} is
$\tau\|[\nabla_x L(Z^*)]_{(\Gamma^*)^c}\|_\infty<\min_{i\in\Gamma^*}|x_i^*|$.
If the off-support gradient is nonzero, this is equivalent to
$\tau<\widehat\tau$ by \eqref{eq:tau_hat}. Otherwise it holds for every
$\tau>0$. Hence \cref{lem:strong_stat_equiv} gives
$(\eps^*,W^*)\in\Lambda_\tau(x^*)$ for $0<\tau<\widehat\tau$.

To compare multipliers across completions in (ii), we show that
RSRCQ at a pair $(\eps^*,W^*)\in\mathcal M_{\Gamma^*}$ makes this set a singleton
(cf.~\cite[Lemma~3.2]{pan2017restricted}).
Take any $(\eps,W)\in\mathcal M_{\Gamma^*}$. By stationarity on $\Gamma^*$,
$(\eps-\eps^*,W-W^*)$ is orthogonal to the first summand in
\eqref{eq:range}. For $Y\in K_*$, normality gives
$\langle W-W^*,Y\rangle=\langle W,Y\rangle\le0$.
By RSRCQ, $(\eps-\eps^*,W-W^*)$ has nonpositive inner product with every vector in
$\R^m\times\Sp$, including itself. Thus $\mathcal M_{\Gamma^*}$ is a singleton, and
\eqref{eq:mult_intersection} completes (i).

\emph{Part (ii).} Either constraint qualification implies RRCQ. Since
$\R_{\Gamma^*}^N\subseteq\R_T^N$ for every $T\in\cJ_s(x^*)$, RCQ holds
on the true support and on each completion. Restriction to these
subspaces preserves local optimality, so $\mathcal M_{\Gamma^*}$ and
every $\mathcal M_T$ are nonempty \cite[Theorem~3.9]{bonnans2013perturbation}.

Under RCN, any $(\eps^*,W^*)\in\mathcal M_{\Gamma^*}$ satisfies RSRCQ.
Thus in either case the uniqueness argument in (i) gives
$\mathcal M_{\Gamma^*}=\{(\eps^*,W^*)\}$. Each $\mathcal M_T$ is a
nonempty subset of this singleton, so \eqref{eq:mult_intersection} gives
$\Lambda^B(x^*)=\{(\eps^*,W^*)\}$. Applying (i) to this Fr\'echet multiplier
gives $\Lambda_\tau(x^*)=\{(\eps^*,W^*)\}$ for every $0<\tau<\widehat\tau$,
which proves strong $\tau$-Lagrangian stationarity.
\end{proof}

Under RRCQ alone, two support completions may have disjoint multiplier sets.
Take $N=3$, $s=2$, $x^*=e_1$, no equalities and
\[
 g(x)=\Diag(x_1-1+x_2,x_1-1+x_3),\qquad
 f(x)=x_1-1+x_2+x_3+\tfrac12\|x-e_1\|^2 .
\]
Near $e_1$ at least one of $x_2,x_3$ vanishes at any sparse feasible
point. The linear part of $f$ is then a nonnegative diagonal entry of
$g$, so $e_1$ is a strict local minimizer. RRCQ holds since
$Dg(e_1)e_1=I_2$. On $\{1,2\}$ and $\{1,3\}$ the respective
multipliers are $\Diag(-1,0)$ and $\Diag(0,-1)$. A common multiplier
would require $W_{11}=W_{22}=-1$ and $\tr W=-1$, which is impossible.

\Needspace{7\baselineskip}
\begin{theorem}[First-order sufficient optimality condition]\label{thm:sufficient_optimality}
Suppose $f$ is convex, $h$ is affine, and $g$ is concave in the Loewner
order. Given $\tau>0$, let $x^*$ be a strong $\tau$-Lagrangian stationary
point with multipliers $(\eps^*,W^*)$ and set $\Gamma^*=\supp(x^*)$.
\begin{enumerate}
\item[(i)] If $|\Gamma^*|=s$, then $x^*$ is a local minimizer of \eqref{prob:SNLSDP}.
\item[(ii)] If $|\Gamma^*|<s$, then $x^*$ is a global minimizer of \eqref{prob:SNLSDP}.
\end{enumerate}
\end{theorem}
\begin{proof}
By \cref{lem:strong_stat_equiv}, $W^*\preceq0$. Thus the concavity of
$g$ in the Loewner order implies that $x\mapsto\langle W^*,g(x)\rangle$
is convex. Since $f$ is convex and $h$ is affine, $L(\cdot,\eps^*,W^*)$
is convex as well. For any $x\in\Omega$ with $h(x)=0$ and $g(x)\succeq0$,
we have $\langle W^*,g(x)\rangle\le0$, so $L(x,\eps^*,W^*)\le f(x)$.
Equality holds at $x^*$ by complementarity. The first-order inequality
for the convex Lagrangian now gives
\[
 f(x)\ge L(x,\eps^*,W^*)\ge f(x^*)+\langle \nabla_x L(Z^*),x-x^*\rangle .
\]
It suffices to show that the last inner product vanishes.

For (i), choose $0<\delta<\min_{i\in\Gamma^*}|x_i^*|$. If $x$ is feasible
for \eqref{prob:SNLSDP} and $\|x-x^*\|<\delta$, then $x_i\ne0$ for
every $i\in\Gamma^*$. Since $\|x\|_0\le s=|\Gamma^*|$, we have $\supp(x)=\Gamma^*$.
Thus $(x-x^*)_{(\Gamma^*)^c}=0$, while
$[\nabla_x L(Z^*)]_{\Gamma^*}=0$ by \eqref{eq:stat_equiv_cond}.
The inner product is zero, proving local optimality.

For (ii), \eqref{eq:stat_equiv_cond} gives $\nabla_x L(Z^*)=0$.
Hence $f(x)\ge f(x^*)$ for every $x\in\Omega$ with $h(x)=0$ and
$g(x)\succeq0$. This proves global optimality for \eqref{prob:SNLSDP} and for
the problem obtained by dropping the sparsity constraint $\|x\|_0\le s$.
\end{proof}

\section{Nonsingularity of selected generalized Jacobian elements}\label{sec:nonsing}
For $\tau>0$, let $Z^*=(x^*,\eps^*,W^*)$ be a strong $\tau$-Lagrangian stationary pair.
By \cref{thm:stat_eq_equivalence}, $Z^*$ is a common zero of $F(\cdot;T)$
for all $T\in\cJ_s(x^*)$. Under RCN, \cref{lem:first_order_necessary}(ii)
gives such a pair at a local minimizer for all sufficiently small $\tau>0$.

When $|\Gamma^*|<s$, a semismooth Newton method for these equations
must accommodate several choices of $T$. If $g(x^*)+W^*$ has a zero
eigenvalue, $\Pi_+$ also admits several generalized derivatives. We seek
one that yields a nonsingular Newton matrix for every completion.
We begin with the spectral decomposition of $g(x^*)+W^*$.

\subsection{Restricted second-order conditions}\label{sec:spectral_geometry}
Write $A(Z)=g(x)+W$ and $A^*=A(Z^*)$. For any $A\in\Sp$ let
$\mathcal O^p(A)$ consist of the orthogonal matrices $P$ such that
$A=P\Diag(\lambda)P^\top$ with $\lambda_1\ge\cdots\ge\lambda_p$.
Partition the indices into $\alpha,\beta,\gamma$ according as
$\lambda_i$ is positive, zero or negative. Put $J=\beta\cup\gamma$
and write $\widetilde Y=P^\top YP$. For $P\in\mathcal O^p(A^*)$, complementarity gives
\[
 G^*=P_\alpha\Diag(\lambda_\alpha)P_\alpha^\top,\qquad
 W^*=P_\gamma\Diag(\lambda_\gamma)P_\gamma^\top .
\]
Thus $P_J$ denotes the columns spanning $\ker G^*$.
The tangent cone $T_{\Kp}(G^*)$ consists of the $Y\in\Sp$ with
$\widetilde Y_{JJ}\succeq0$ \cite{bonnans2013perturbation}.
Orthogonality to $W^*$ forces $\widetilde Y_{\gamma\gamma}=0$ and
hence $\widetilde Y_{\beta\gamma}=0$. It follows that
\begin{equation}\label{eq:geometry}
\begin{aligned}
 Y\in K_* &\iff \widetilde Y_{\beta\beta}\succeq0,\
              \widetilde Y_{\beta\gamma}=0,\ \widetilde Y_{\gamma\gamma}=0,\\
 Y\in\aff K_* &\iff \widetilde Y_{\beta\gamma}=0,\
                     \widetilde Y_{\gamma\gamma}=0,\\
 Y\in\lin K_*=\lin T_{\Kp}(G^*) &\iff \widetilde Y_{JJ}=0 .
\end{aligned}
\end{equation}
Here $\aff$ denotes the affine hull. We omit empty blocks and set $\mathbb S^0=\{0\}$.

In the homogeneous Newton system, we will use the following form of RCN
to show that the multiplier directions vanish once the primal direction is zero.

\Needspace{5\baselineskip}
\begin{lemma}[Dual form of RCN]\label{lem:RCN_char}
RCN at $x^*$ is equivalent to the following implication for every $(a,Y)\in\R^m\times\Sp$.
\begin{equation}\label{eq:RCN_cond}
 (D^*a+B^*Y)_{\Gamma^*}=0,\quad \widetilde Y_{\alpha,:}=0
       \quad\Longrightarrow\quad (a,Y)=0 .
\end{equation}
\end{lemma}
\begin{proof}
RCN holds if and only if the sum of subspaces in \eqref{eq:range} has
trivial orthogonal complement. A pair $(a,Y)$ lies in this complement precisely when
\[
 \langle a,Dd\rangle+\langle Y,Bd+V\rangle=0
 \qquad (d\in\R_{\Gamma^*}^N,\ V\in\lin T_{\Kp}(G^*)).
\]
Setting $V=0$ gives $\langle D^*a+B^*Y,d\rangle=0$ for all such $d$,
i.e., $(D^*a+B^*Y)_{\Gamma^*}=0$. Setting $d=0$ gives
$\langle Y,V\rangle=0$ for all $V\in\lin T_{\Kp}(G^*)$.
By \eqref{eq:geometry}, this is equivalent to $\widetilde Y$ vanishing
outside the $JJ$ block, i.e., $\widetilde Y_{\alpha,:}=0$.
Conversely, adding the two equalities recovers the identity.
Hence \eqref{eq:RCN_cond} is equivalent to RCN.
\end{proof}

To show that the primal direction $d$ vanishes, we need a second-order
condition that accounts for the curvature of $\Kp$. For $\mathcal C\subseteq\Sp$,
set $\mathcal L(\mathcal C)=\{d\in T_S(x^*):Dd=0,\ Bd\in\mathcal C\}$.
Fix $d$ in the restricted critical cone $\mathcal L(K_*)$. The second-order tangent
set $\mathcal T^2_{\Kp}(G^*,Bd)$ consists of all $Y$ with
$\operatorname{dist}(G^*+tBd+\tfrac12t^2Y,\Kp)=o(t^2)$ along some sequence
$t\downarrow0$. The curvature term is
$\sup\{\langle W^*,Y\rangle:Y\in\mathcal T^2_{\Kp}(G^*,Bd)\}$.

In the homogeneous Newton system, $Bd$ may lie in $\aff K_*$ without
being tangent to $\Kp$ at $G^*$. The second-order tangent set is then
empty, so we use Sun's finite extension~\cite{sun2006strong}
$\Upsilon_M(Y,V)=2\langle Y,VM^\dagger V\rangle$ for $M,Y,V\in\Sp$,
where $\dagger$ denotes the Moore--Penrose inverse.
For $Bd\in K_*$, $\Upsilon_{G^*}(W^*,Bd)$ equals the above support function.
With $H=\nabla^2_{xx}L(Z^*)$ and $C(d)=P^\top(Bd)P$, spectral expansion gives
\begin{equation}\label{eq:restricted_quadratic_form}
\begin{aligned}
 \cQ_*(d)
 &=\langle d,Hd\rangle-\Upsilon_{G^*}(W^*,Bd)\\
 &=\langle d,Hd\rangle+
       2\sum_{i\in\alpha,\ j\in\gamma}
       \frac{-\lambda_j}{\lambda_i}C(d)_{ij}^2 .
\end{aligned}
\end{equation}
\Needspace{3\baselineskip}
\begin{definition}[Restricted second-order conditions]\label{def:RW_SOC}
\begin{enumerate}
\item[(i)] The restricted second-order sufficient condition (RSOSC) requires
$\cQ_*(d)>0$ for all $0\ne d\in\mathcal L(K_*)$, where $C(d)_{\beta\beta}\succeq0$.
\item[(ii)] The restricted strong second-order sufficient condition (RS-SOSC) requires
$\cQ_*(d)>0$ for all $0\ne d\in\mathcal L(\aff K_*)$, with $C(d)_{\beta\beta}$ unrestricted.
\item[(iii)] The restricted weak second-order condition (RW-SOC) requires
$\cQ_*(d)>0$ for all $0\ne d\in\mathcal L(\lin K_*)$, where $C(d)_{\beta\beta}=0$.
\end{enumerate}
\end{definition}

By \eqref{eq:geometry},
$\mathcal L(\lin K_*)\subseteq\mathcal L(K_*)\subseteq\mathcal L(\aff K_*)$,
so $\mathrm{RS\mbox{-}SOSC}\Rightarrow\mathrm{RSOSC}\Rightarrow
\mathrm{RW\mbox{-}SOC}$.
By \eqref{eq:tangent}, RW-SOC tests all completions. W-SOC uses $\R^N$ in place
of $T_S(x^*)$ and implies RW-SOC, while RCN implies CN.
In \cref{thm:nonsingularity}(i), the chosen generalized derivative of $\Pi_+$
sets the $\beta\beta$ block to zero, forcing $C(d)_{\beta\beta}=0$.
Thus RW-SOC applies. For an arbitrary choice, only $d\in\mathcal L(\aff K_*)$
is guaranteed, so part (ii) uses RS-SOSC.

\subsection{Generalized derivatives of the equations}
For fixed $T$, only $\Pi_+$ in \eqref{eq:Lagrangian_Eq} can be nonsmooth.
For locally Lipschitz $\Phi$, limits of $D\Phi(z^\nu)$ at differentiability
points $z^\nu\to z$ form the Bouligand generalized Jacobian $\partial_B\Phi(z)$.
Its convex hull is the Clarke generalized Jacobian $\partial_C\Phi(z)$
\cite{clarke1990optimization,qi1993convergence}. Following
\cite{gowda2004inverse,meng2005semismoothness}, we call $\Phi$ strongly
$G$-semismooth at $z$ if
\begin{equation}\label{eq:strongsemi}
 \Phi(z+v)-\Phi(z)-Vv=O(\|v\|^2)
 \quad\text{uniformly for }V\in\partial_C\Phi(z+v),\quad v\to0 .
\end{equation}
An $o(\|v\|)$ bound gives $G$-semismoothness. (Strong) semismoothness also requires
directional differentiability \cite{mifflin1977semismooth,qi1993nonsmooth}. We recall the derivatives of $\Pi_+$ \cite{feng2025quadratically,sun2006strong,sun2002semismooth}.

\Needspace{5\baselineskip}
\begin{proposition}\label{prop:partial_Pi}
The map $\Pi_+$ is strongly semismooth. For fixed $P\in\mathcal O^p(A)$,
$\cV\in\partial_B\Pi_+(A)$ if and only if there exists
$\cW\in\partial_B\Pi_{\mathbb S_+^{|\beta|}}(0)$ such that for all $Y\in\Sp$,
\begin{equation}\label{eq:V0_def}
 P^\top\cV(Y)P=
 \begin{bmatrix}
 \widetilde Y_{\alpha\alpha} & \widetilde Y_{\alpha\beta} &
                         \Xi\circ\widetilde Y_{\alpha\gamma}\\
 * & \cW(\widetilde Y_{\beta\beta}) & 0\\
 * & * & 0
 \end{bmatrix},
 \qquad
 \Xi_{ij}=\frac{\lambda_i}{\lambda_i-\lambda_j}
 \quad(i\in\alpha,\ j\in\gamma),
\end{equation}
where $*$ fills the symmetric blocks and $\circ$ is the entrywise
product. Replacing both Bouligand
Jacobians by Clarke Jacobians gives the corresponding Clarke formula.
In particular, $\cW=0$ and $\cW=I$ give Bouligand elements
$\cV_0(A)$ and $\cV_I(A)$ independent of the eigenbasis.
Replacing $\cW(\widetilde Y_{\beta\beta})$ by
$\Pi_{\mathbb S_+^{|\beta|}}(\widetilde Y_{\beta\beta})$ gives
$P^\top\Pi_+'(A;Y)P$.
\end{proposition}

For $t>0$, $A\pm tP_\beta P_\beta^\top$ are nonsingular, so $\Pi_+$ is differentiable there.
On the $\beta\beta$ block its derivative is zero for the negative shift and
the identity for the positive shift. Letting $t\downarrow0$ gives
$\cV_0(A)$ and $\cV_I(A)$, respectively. Both are independent of the basis
since $P_\beta P_\beta^\top$ projects orthogonally onto $\ker A$.

The PSD projector is the gradient of the convex function
$Y\mapsto\frac12\|\Pi_+(Y)\|_F^2$. Its derivatives are thus self-adjoint and
positive semidefinite. Their norms are at most one since $\Pi_+$ is nonexpansive.
Taking limits and convex combinations gives $0\preceq\cW\preceq I$.

For a fixed $T$ and arbitrary $Z$, write
$D_Z=Dh(x)$, $B_Z=Dg(x)$ and $H_Z=\nabla^2_{xx}L(Z)$.
For a projector derivative $\cV$ at $A(Z)$, define
\begin{equation}\label{eq:U_star}
 \cU_{\cV}(Z;T)
 \begin{pmatrix}d\\a\\Y\end{pmatrix}
 =
 \begin{pmatrix}
 (H_Zd+D_Z^*a+B_Z^*Y)_T\\
 d_{T^c}\\
 D_Zd\\
 \cV(B_Zd+Y)-B_Zd
 \end{pmatrix}.
\end{equation}
As $\cV$ ranges over $\partial_B\Pi_+(A(Z))$, this gives
\emph{exactly} $\partial_B F(Z;T)$. In fact, any sequence of projector
differentiability points $A^\nu\to A(Z)$ is realized at fixed $x,\eps$
by taking $W^\nu=A^\nu-g(x)$. Conversely, differentiability of $F$
in $W$ requires differentiability of $\Pi_+$ there. The other blocks
are smooth, and taking convex hulls gives the Clarke representation.
We denote the choices $\cV_0$ and $\cV_I$ by $\cU_0(Z;T)$ and
$\cU_I(Z;T)$, and their values at the root by $\cU_0^*(T)$ and
$\cU_I^*(T)$.

\subsection{A derivative valid on every completion}
\begin{theorem}[Nonsingularity]\label{thm:nonsingularity}
Let $x^*$ be a strong $\tau$-Lagrangian stationary point with
multipliers $(\eps^*,W^*)$, where $\tau>0$. Suppose RCN holds
on $\Gamma^*=\supp(x^*)$. Then for each
$T\in\cT(Z^*;\tau)=\cJ_s(x^*)$ the following hold.
\begin{enumerate}
\item[(i)] Under RW-SOC, $\cU_0^*(T)\in\partial_B F(Z^*;T)$ is nonsingular.
\item[(ii)] Under RS-SOSC, every element of $\partial_C F(Z^*;T)$ is nonsingular.
\end{enumerate}
\end{theorem}
\begin{proof}
Fix $T\in\cJ_s(x^*)$ and a Clarke element \eqref{eq:U_star} at $Z^*$.
Any kernel vector $(d,a,Y)$ satisfies $d\in\R_T^N\subseteq T_S(x^*)$
and $Dd=0$. Write $C=C(d)$. By \eqref{eq:geometry}, we need $C_{JJ}=0$
to apply RW-SOC. In the cone row only the $\beta\beta$ block
depends on $\cW$, and the choice $\cW=0$ in (i) forces $C_{\beta\beta}=0$.
For general $\cW$, write its argument as
$M=C_{\beta\beta}+\widetilde Y_{\beta\beta}$.
Then \eqref{eq:V0_def} gives
\begin{equation}\label{eq:blocks}
\begin{aligned}
 \widetilde Y_{\alpha\alpha}&=0,\quad
 \widetilde Y_{\alpha\beta}=0,\quad C_{\beta\gamma}=0,\quad
 C_{\gamma\gamma}=0,\\
 \widetilde Y_{ij}&=-(\lambda_j/\lambda_i)C_{ij}
                    &&(i\in\alpha,\ j\in\gamma),\\
 C_{\beta\beta}&=\cW M,\qquad
 \widetilde Y_{\beta\beta}=(I-\cW)M .
\end{aligned}
\end{equation}
The second line follows from $C_{ij}=\Xi_{ij}(C_{ij}+\widetilde Y_{ij})$.
By \eqref{eq:geometry}, $d\in\mathcal L(\aff K_*)$ in both cases and
$d\in\mathcal L(\lin K_*)$ in (i). To evaluate $\cQ_*(d)$, we pair
the first row of \eqref{eq:U_star} with $d_T$ and use $Dd=0$ to obtain
\begin{equation}\label{eq:allU_energy}
\begin{aligned}
 0&=\langle d,Hd\rangle+\langle C,\widetilde Y\rangle\\
  &=\cQ_*(d)+\langle\cW M,(I-\cW)M\rangle .
\end{aligned}
\end{equation}
The $\alpha\gamma$ and $\gamma\alpha$ blocks contribute
$2\sum_{i\in\alpha,j\in\gamma}(-\lambda_j/\lambda_i)C_{ij}^2$,
the curvature term in \eqref{eq:restricted_quadratic_form}.

Since $0\preceq\cW\preceq I$ implies $\cW(I-\cW)\succeq0$,
\eqref{eq:allU_energy} gives $\cQ_*(d)\le0$, with equality for $\cW=0$.
Thus $d=0$ by RW-SOC in (i) and by RS-SOSC in (ii).
Now $\widetilde Y_{\alpha,:}=0$ and $(D^*a+B^*Y)_T=0$.
Restricting the latter equality to $\Gamma^*\subseteq T$ gives
$(D^*a+B^*Y)_{\Gamma^*}=0$. Hence RCN and \cref{lem:RCN_char} imply
$(a,Y)=0$. Thus in both cases the square operator has trivial kernel and is nonsingular.
\end{proof}

Feng et al.~\cite[Proposition~5]{feng2025quadratically} characterized
nonsingularity of the $\cV_0$ choice for a fixed convex problem.
Bao et al.~\cite[Corollary~3]{bao2026stratification} studied the
existence of a nonsingular Clarke element. Here we characterize
the prescribed choice on all completions, allowing nonconvex data.

\begin{proposition}[Characterization under RCN]\label{prop:converse}
Let $x^*$ be a local minimizer of \eqref{prob:SNLSDP} satisfying
RCN on $\Gamma^*$, and suppose $Z^*$ satisfies \eqref{eq:common}.
Then the following are equivalent.
\begin{enumerate}
\item[(i)] RW-SOC holds at $Z^*$.
\item[(ii)] $\cU_0^*(T)$ is nonsingular for every $T\in\cJ_s(x^*)$.
\end{enumerate}
\end{proposition}
\begin{proof}
The forward implication follows from \cref{thm:stat_eq_equivalence,thm:nonsingularity}(i).
For the converse, assume (ii), fix $T\in\cJ_s(x^*)$ and define
\begin{equation}\label{eq:branch_constraint}
 \mathcal A_T\colon\R_T^N\longrightarrow\R^m\times\mathbb S^{|J|},
 \qquad \mathcal A_Td=(Dd,C(d)_{JJ}).
\end{equation}
By \eqref{eq:geometry}, $\ker\mathcal A_T=\R_T^N\cap\mathcal L(\lin K_*)$.
For $d$ in this kernel, local minimality gives $\cQ_*(d)\ge0$.
If equality holds, we extend $d$ to a kernel vector of $\cU_0^*(T)$.

As $x^*+td$ need not be feasible, we seek a feasible curve with velocity
$d$ at $x^*$ (cf.~\cite{fukuda2023weak}). Write $G(x)=P^\top g(x)P$. For $x\in\R_T^N$ near $x^*$ set
\[
 \Phi(x)=\bigl(h(x),G_{JJ}(x)-G_{J\alpha}(x)G_{\alpha\alpha}(x)^{-1}
 G_{\alpha J}(x)\bigr),
\]
omitting empty blocks. Here $G_{\alpha\alpha}(x)\succ0$ when present, so a zero Schur
complement ensures $g(x)\succeq0$ and determines the second derivative of $G_{JJ}$
along the curve. Since $G_{\alpha J}(x^*)=0$, $D\Phi(x^*)=\mathcal A_T$.

We can correct $x^*+td$ on $\Gamma^*$ alone. For any
$(b,M)\in\R^m\times\mathbb S^{|J|}$, apply \eqref{eq:range} to $(b,P_JMP_J^\top)$.
Taking the $JJ$ block in the basis $P$ and using \eqref{eq:geometry}
gives $\mathcal A_Tu=(b,M)$ for some $u\in\R_{\Gamma^*}^N$.
Choose a linear right inverse $R$ of $\mathcal A_T$ with range in
$\R_{\Gamma^*}^N\subseteq\R_T^N$. In $\Phi(x^*+td+Rz)=0$ the derivative
in $z$ at $(0,0)$ is $\mathcal A_TR=I$. The implicit function theorem gives
a $C^2$ solution with $z(0)=0$. Differentiating gives
$z'(0)=-\mathcal A_Td=0$. Thus $x(t)=x^*+td+Rz(t)\in\R_T^N$ is
feasible for small $|t|$ and $x'(0)=d$.

Since $G_{\alpha J}(x^*)=0$, differentiating the Schur complement twice gives
\[
 \left.\frac{d^2}{dt^2}G_{JJ}(x(t))\right|_{t=0}
   =2C(d)_{J\alpha}\Diag(\lambda_\alpha)^{-1}C(d)_{\alpha J}.
\]
Since $x''(0)\in\R_T^N$, stationarity on $T$ gives
$\langle\nabla_x L(Z^*),x''(0)\rangle=0$. With $h(x(t))=0$ and
$W^*=P_\gamma\Diag(\lambda_\gamma)P_\gamma^\top$, local minimality and
the chain rule for $L$ give
\[
 \begin{aligned}
 0\le(f\circ x)''(0)
 &=\langle d,Hd\rangle-\langle W^*,(g\circ x)''(0)\rangle\\
 &=\langle d,Hd\rangle-2\langle W^*,(Bd)(G^*)^\dagger(Bd)\rangle=\cQ_*(d).
 \end{aligned}
\]

Suppose $\cQ_*(d)=0$. We seek $a,Y$ with $(d,a,Y)\in\ker\cU_0^*(T)$.
For $\cW=0$, \eqref{eq:blocks} requires $C(d)_{JJ}=0$ and fixes all
blocks of $\widetilde Y$ except $\widetilde Y_{JJ}$. To solve for $a$
and this block, take any $e\in\R_T^N$. The cross blocks give
\[
 \langle Be,Y\rangle=\langle C(e)_{JJ},\widetilde Y_{JJ}\rangle+
 2\sum_{i\in\alpha,j\in\gamma}\frac{-\lambda_j}{\lambda_i}C(e)_{ij}C(d)_{ij}.
\]
Let $Q_T$ be the self-adjoint operator representing $\cQ_*$ on $\R_T^N$.
Adding $\langle e,Hd+D^*a\rangle$ gives the inner product of $e$
with $Q_Td+\mathcal A_T^*(a,\widetilde Y_{JJ})$ by \eqref{eq:restricted_quadratic_form}.
Since $e$ is arbitrary, the kernel equations reduce to
\begin{equation}\label{eq:compressed_kernel}
 Q_Td+\mathcal A_T^*(a,\widetilde Y_{JJ})=0,\qquad
 \mathcal A_Td=0,\qquad d\in\R_T^N.
\end{equation}

To solve \eqref{eq:compressed_kernel}, take any $e\in\ker\mathcal A_T$.
For all $t\in\R$, $d+te$ lies in the same kernel, so
$0\le\cQ_*(d+te)=2t\langle e,Q_Td\rangle+t^2\cQ_*(e)$.
Since $t$ can have either sign, $\langle e,Q_Td\rangle=0$.
Thus $-Q_Td\in(\ker\mathcal A_T)^\perp=\operatorname{range}\mathcal A_T^*$.
Choose $a,\widetilde Y_{JJ}$ satisfying \eqref{eq:compressed_kernel}
and recover the remaining blocks from \eqref{eq:blocks}.
Then $(d,a,P\widetilde YP^\top)\in\ker\cU_0^*(T)$, so (ii) gives $d=0$.
Finally, $\mathcal L(\lin K_*)=\bigcup_{T\in\cJ_s(x^*)}\ker\mathcal A_T$
by \eqref{eq:tangent} and \eqref{eq:geometry}, proving (i).
\end{proof}

\begin{remark}[Intermediate choices]\label{prop:convex_nonsingularity}
Under the assumptions of \cref{thm:nonsingularity}(i), the Clarke
element $(1-\theta)\cU_0^*(T)+\theta\cU_I^*(T)$ is nonsingular for all
sufficiently small $\theta\ge0$, uniformly over the finite family by
continuity. If the convexity assumptions of
\cref{thm:sufficient_optimality} also hold, this extends to $0<\theta<1$.
Indeed, $H\succeq0$ gives $\cQ_*\ge0$, and $\cW=\theta I$ in
\eqref{eq:allU_energy} adds $\theta(1-\theta)\|M\|_F^2$. Hence $M=0$
and the proof of \cref{thm:nonsingularity}(i) applies.
\end{remark}

\Needspace{3\baselineskip}
\begin{example}[Loss of nondegeneracy after restriction]\label{ex:feng_sparse}
Consider the quadratic SDP of \cite[Example~4]{feng2025quadratically}.
For $X\in\mathbb S^2$, minimize
$\frac12(x_{11}-1)^2+\frac12(x_{22}-2x_{12})^2$ subject to
$(1-\langle E,X\rangle,X)\in\R_+\times\mathbb S_+^2$,
where $E$ is the all-ones matrix. At $\bar X=\Diag(1,0)$ take both
multipliers zero. For $\Delta X=\left[\begin{smallmatrix}a&b\\b&c\end{smallmatrix}\right]$
the derivative modulo the lineality space of the tangent cone is
\[
 (a,b,c)\longmapsto (-(a+2b+c),c).
\]
It is onto, giving CN. On its kernel $c=0$ and $a=-2b$, so the weak
curvature is $a^2+(c-2b)^2=8b^2$. Thus W-SOC holds and the full-space
zero-block linearization is nonsingular by the same kernel argument.

Allow at most one nonzero upper-triangular entry. The objective
gradient vanishes at $\bar X$, giving strong stationarity for all
$\tau>0$. Only $(1,1)$ is selected, so the map reduces to
$a\mapsto(-a,0)$ and RCN fails. Replacing the two inactive stationarity
rows by $b=c=0$ removes $Y_{22}$ from the system. The cone rows
give $a=Y_{11}=Y_{12}=0$ and the sole stationarity row sets the scalar
multiplier increment to zero. Only $Y_{22}$ is free, so the rank drops
from seven to six.
\end{example}

RW-SOC need not imply W-SOC even under RCN. Take $s=1$, $g\equiv1$,
$f(x)=\frac12(x_1-1)^2-\frac12x_2^2$ and no equalities. At $x^*=(1,0)$,
RCN holds and $T_S(x^*)=\R e_1$. For $W^*=0$, the weak curvature is
positive on nonzero multiples of $e_1$ and equals $-1$ on $e_2$. Thus the pairs
(RCN, RW-SOC) and (CN, W-SOC) are incomparable.

\begin{example}[Derivative selection on different support completions]\label{ex:selected_vs_all}
Let $s=4$ and omit equalities. For $x\in\R^5$ put
$u=(x_1-1,x_2-1,x_3-1)^\top$.

For the matrix units $E_{ij}$ write $S_{ij}=(E_{ij}+E_{ji})/\sqrt2$
when $i\ne j$. Take
\begin{align*}
 f(x)&=\tfrac12\|u\|^2+\tfrac14(x_4^4+x_5^4)+u_3+x_4,\\
 g(x)&=E_{11}+(u_1+x_5)E_{22}+(u_3+x_4)E_{33}
               +u_1 S_{13}+u_2 S_{23}.
\end{align*}
At $x^*=(1,1,1,0,0)^\top$, $W^*=-E_{33}$ gives $\nabla_x L(Z^*)=0$ and
$A^*=\Diag(1,0,-1)$. The pair satisfies \eqref{eq:strong_stat_sys}
for every $\tau>0$. Moreover, $g_{33}(x)=u_3+x_4\ge0$ at every
feasible point, so $x^*$ is the unique global minimizer.

The two completions are $T_j=\{1,2,3,j\}$, $j=4,5$. In orthonormal
coordinates the lower $2\times2$ block of $Bd$ is represented by
$(d_1+d_5,d_2,d_3+d_4)$. This map is onto on $\R_{\Gamma^*}^5$,
proving RCN. By \eqref{eq:restricted_quadratic_form},
$\cQ_*(d)=2d_1^2+d_2^2+d_3^2$. Setting the three block coordinates to
zero leaves the weak directions $\R(e_4-e_3)$ on $T_4$ and
$\R(e_5-e_1)$ on $T_5$. Thus RW-SOC holds. RS-SOSC fails since
$Be_5=E_{22}\in K_*$ and $\cQ_*(e_5)=0$.

By \cref{thm:nonsingularity}(i), $\cU_0^*(T_j)$ has rank 11 for $j=4,5$.
In the kernel of $\cU_I^*(T_j)$, \eqref{eq:allU_energy} and
$C_{\gamma\gamma}=0$ force $d_1=\cdots=d_4=0$, and RCN determines
$Y$ uniquely given $d$. On $T_4$, the inactive row gives $d_5=0$,
so the rank is 11. On $T_5$, $He_5=0$ and $\cV_I(A^*)Be_5=Be_5$,
so $(e_5,0)$ spans the kernel and the rank is 10.
For fixed $\tau>0$ and small $t>0$, $(x^*+te_j,W^*-tBe_j)$ preserves
$A^*$ and uniquely selects $T_j$.
\end{example}

\section{Spectral correction and local convergence}\label{sec:lsnc}
\Cref{thm:nonsingularity}(i) establishes nonsingularity at $Z^*$.
In the local convergence analysis we must also account for possible
changes in the index set $T$ and the spectral partition of $A(Z)$
near $Z^*$.

\subsection{LSNC framework}\label{sec:framework}
LSNC selects $T_k\in\cT(Z^k;\tau)$. To obtain $F(Z^*;T_k)=0$ from
\eqref{eq:common}, we need $T_k$ to be admissible at $Z^*$. We show this for all
$Z^k$ near $Z^*$.

\begin{lemma}[Stability of the admissible sets]\label{lem:T_subset}
Suppose \eqref{eq:common} holds. Then for all $Z$ with
$\|Z-Z^*\|\le\delta^*$, where $\delta^*>0$ is specified below,
\begin{equation}\label{eq:T_stability}
 \cT(Z;\tau)\subseteq\cT(Z^*;\tau),\qquad
 \Gamma^*\subseteq\supp(x)\cap T\quad(T\in\cT(Z;\tau)).
\end{equation}
If $|\Gamma^*|=s$ and $x\in S$, then $\supp(x)=\Gamma^*$ and
$\cT(Z;\tau)=\{\Gamma^*\}$.
\end{lemma}
\begin{proof}
The $C^1$ map $Z\mapsto\nabla_x L(Z)$ is Lipschitz with constant $L_1$
on some closed ball of radius $\delta_0$ about $Z^*$ in $\cZ$. If $\Gamma^*=\varnothing$,
take $\delta^*=\delta_0$ and use \cref{thm:stat_eq_equivalence}.
Otherwise set $a=\min_{i\in\Gamma^*}|x_i^*|$. By \eqref{eq:stat_equiv_cond}
we can take
\[
 \chi=a-\tau\|[\nabla_x L(Z^*)]_{(\Gamma^*)^c}\|_\infty>0,\qquad
 \delta^*=\min\left\{\delta_0,\frac a2,\frac{\chi}{2(1+\tau L_1)}\right\}.
\]
Then $|x_i|\ge a/2$ on $\Gamma^*$. The perturbation
$e=x-x^*-\tau(\nabla_x L(Z)-\nabla_x L(Z^*))$ satisfies $\|e\|\le(1+\tau L_1)\delta^*\le\chi/2$.
For $i\in\Gamma^*$ and $j\notin\Gamma^*$,
\[
 |u_i(Z)|-|u_j(Z)|\ge\chi-|e_i|-|e_j|\ge\chi-\sqrt2\|e\|>0 .
\]
Thus every admissible set contains $\Gamma^*$. The claims follow
from \cref{thm:stat_eq_equivalence} and $|T|=s$.
\end{proof}

By \cref{lem:T_subset,thm:stat_eq_equivalence}, for $Z^k$ sufficiently
close to a strong stationary pair $Z^*$,
\[
 T_k\in\cT(Z^k;\tau)\quad\Longrightarrow\quad
 T_k\in\cT(Z^*;\tau)\quad\Longrightarrow\quad F(Z^*;T_k)=0 .
\]
LSNC linearizes one system at each step. Throughout this neighborhood, all such
systems share the zero $Z^*$ even if $T_k$ changes.

Even for fixed $T$, $\cU_0(Z;T)$ need not be continuous at $Z^*$.
As a positive eigenvalue of $A(Z)$ tends to zero, the projector
derivative preserves the corresponding diagonal entry. At $Z^*$,
$\cV_0(A^*)$ sets that entry to zero. To control this discontinuity
we use the spectral correction of Feng, Ding and Li \cite{feng2025quadratically}.

At a raw point $\widehat Z=(\widehat x,\widehat\eps,\widehat W)$,
write $\widehat A=A(\widehat Z)=\sum_i\widehat\lambda_i p_i p_i^\top$
in an orthonormal eigenbasis. For $r>0$ define
\begin{equation}\label{eq:correction_map}
 S_r(\widehat A)=\sum_{|\widehat\lambda_i|\le r}
                 \widehat\lambda_i p_i p_i^\top,\qquad
 \cP_r(\widehat Z)=
 (\widehat x,\widehat\eps,\widehat W-S_r(\widehat A)).
\end{equation}
Whole eigenspaces are retained or removed, so the map is well defined.
The correction leaves $\widehat x$ fixed and subtracts
$Dg(\widehat x)^*S_r(\widehat A)$ from $\nabla_x L(\widehat Z)$.
This can reverse the order of
nearly tied scores. We therefore set $Z^k=\cP_r(\widehat Z^k)$
before selecting the $s$ largest entries of $u^k=x^k-\tau \nabla_x L(Z^k)$
in magnitude. Any choice $T_k\in\cT(Z^k;\tau)$ is allowed at a tie.

With $F_k=F(Z^k;T_k)$, the exact Newton equation is
\begin{equation}\label{eq:newton_step}
 \cU_k d^k=-F_k,\qquad
 \cU_k=\cU_0(Z^k;T_k)\in\partial_B F(Z^k;T_k).
\end{equation}
Write $d^k=(d_x^k,d_\eps^k,d_W^k)$. The inactive rows give
\[
 (d_x^k)_{T_k^c}=-x^k_{T_k^c},\qquad
 (x^k+d_x^k)_{T_k^c}=0 .
\]
We solve for the $s$ components of $(d_x^k)_{T_k}$ and the multiplier increments.
The reduced system has order $s+m+p(p+1)/2$. Enforcing the inactive rows exactly ensures
$\supp(\widehat x^{k+1})\subseteq T_k$ even for an inexact solve.

\Cref{algorithm:ASN} allows an inexact solve of \eqref{eq:newton_step}.
We stop if $\|F_k\|\le\epsilon$. Otherwise, $\|F_k\|$ determines
the accuracy of the linear solve. We choose $d^k$ so that
\[
 \|\cU_k d^k+F_k\|\le\min\{\eta,\|F_k\|^\mu\}\|F_k\|,
 \qquad \eta\ge0,\quad 0<\mu\le1 .
\]
Setting $\eta=0$ gives the exact step. After back-substitution
the test is imposed on the full system. The next iterate is
$Z^{k+1}=\cP_r(Z^k+d^k)$.

\begin{algorithm}[htbp]
\caption{Lagrange semismooth Newton method with correction (LSNC)}
\label{algorithm:ASN}
\begin{algorithmic}[1]
\State Choose $\widehat Z^0$, $\tau,r>0$, $\epsilon,\eta\ge0$ and $0<\mu\le1$.
\For{$k=0,1,\ldots$}
\State Set $Z^k=\cP_r(\widehat Z^k)$ and choose any $T_k\in\cT(Z^k;\tau)$.
\State Set $F_k=F(Z^k;T_k)$. If $\|F_k\|\le\epsilon$, return $Z^k$.
\State Form $\cU_k=\cU_0(Z^k;T_k)$ by \eqref{eq:V0_def} and \eqref{eq:U_star}.
\State Find $d^k$ with $\|\cU_k d^k+F_k\|\le\min\{\eta,\|F_k\|^\mu\}\|F_k\|$.
\State Set $\widehat Z^{k+1}=Z^k+d^k$.
\EndFor
\end{algorithmic}
\end{algorithm}

\noindent\Cref{theo:alg-convergence} allows errors in all rows of \eqref{eq:newton_step}. Under its assumptions,
$F(Z^k;T_k)=0$ implies $Z^k=Z^*$ for any choice of $T_k\in\cT(Z^k;\tau)$.

\FloatBarrier
\begin{example}[Effect of spectral correction]\label{ex:spectral_correction}
We revisit Example~\ref{ex:selected_vs_all} to isolate the effect
of correction at a fixed index set.
Fix $\tau>0$ and $0<r<1$. Take exact steps with $\epsilon=0$ from
$\widehat Z(t)=(x^*+te_5,W^*)$ for sufficiently small $0<t<r$.
The fourth score is zero. The fifth is $t-\tau t^3$ without correction
and $(1+\tau)t-\tau t^3$ with correction. Thus both runs select $T_5$.

Without correction, $A(\widehat Z(t))=\Diag(1,t,-1)$ and the projector
derivative fixes $E_{22}$, so \eqref{eq:V0_def} and \eqref{eq:U_star}
give the singular limit $\cU_0(\widehat Z(t);T_5)\to\cU_I^*(T_5)$
as $t\downarrow0$.
The cone row leaves $d_5$ free and gives $Y_{11}=Y_{12}=Y_{22}=0$,
$d_3+d_4=0$, $\sqrt2Y_{13}=d_1$ and $t\sqrt2Y_{23}=d_2$.
Since $d_4=0$, the first three stationarity rows give $d_1=d_2=Y_{33}=0$.
The fifth reduces to $3t^2d_5=-t^3$. Thus the step is $(-te_5/3,0)$
and the iterates $(x^*+(2/3)^k te_5,W^*)$ converge Q-linearly.

With correction, $Z^0=(x^*+te_5,W^*-tE_{22})$ satisfies $A(Z^0)=A^*$,
so $\cU_0(Z^0;T_5)$ tends to the nonsingular matrix $\cU_0^*(T_5)$.
The cone equation now couples $d_1$ and $d_5$. In fact,
\[
 d_1+d_5=-t,\qquad 2d_1+Y_{22}=t,\qquad
 3t^2d_5+Y_{22}=t-t^3 .
\]
Writing $\delta=2t^3/(2+3t^2)$, substitution in \eqref{eq:U_star} gives
\[
 \widehat x^1=x^*+\delta(e_5-e_1),\qquad
 \widehat W^1=W^*+2\delta E_{22}-\delta S_{13}.
\]
The shifted eigenvalues are $2\delta$ and $\pm\sqrt{1+2\delta^2}$.
Since $2\delta<t<r<1$, the next correction removes $2\delta E_{22}$, giving
\begin{equation}\label{eq:example_step}
 \|Z^0-Z^*\|=\sqrt2\,t,\qquad
 \|Z^1-Z^*\|=\frac{2\sqrt3\,t^3}{2+3t^2}.
\end{equation}
This cubic estimate concerns only the first step on this ray.
For $\mu=1$, \cref{theo:alg-convergence} guarantees at least
quadratic convergence of the corrected iterates.
\end{example}

\subsection{Uniform nonsingularity and local rates}
Let $\rho_*=\min\{|\lambda_i(A^*)|:\lambda_i(A^*)\ne0\}$ with
$\min\varnothing=+\infty$. As in \cref{sec:nonsing}, the index sets
$\alpha,\beta,\gamma$ refer to $A^*$.

\begin{proposition}\label{prop:nonsingularity_correction}
Fix $\tau>0$ and suppose $Z^*$ satisfies \eqref{eq:common}.
Assume RCN on $\Gamma^*=\supp(x^*)$ and RW-SOC at $Z^*$.
Fix $0<r<\rho_*$. There exist $\delta_r>0$ and $C_P,\kappa\ge1$ with the following
property. For each $\widehat Z$ with $\|\widehat Z-Z^*\|<\delta_r$, let
$Z=\cP_r(\widehat Z)$. Then for every $T\in\cT(Z;\tau)$,
\begin{equation}\label{eq:uniform_bound}
 \|Z-Z^*\|\le C_P\|\widehat Z-Z^*\|,\qquad
 \|\cU_0(Z;T)^{-1}\|\le\kappa .
\end{equation}
\end{proposition}
\begin{proof}
By Weyl's inequality \cite{horn2013matrix}, for $\widehat Z$ close
to $Z^*$ precisely the eigenvalues indexed by $\beta$ lie in $[-r,r]$.
Thus $\|S_r(\widehat A)\|_F\le\sqrt{|\beta|}\,\|\widehat A-A^*\|_2$,
where $\|\cdot\|_2$ is the spectral norm. Local Lipschitz continuity
of $A$ gives the first bound. The correction restores the numbers
of positive, zero and negative eigenvalues of $A^*$.

Suppose the inverse bound fails. Then there exist $\widehat Z^\nu\to Z^*$,
$Z^\nu=\cP_r(\widehat Z^\nu)$ and $T_\nu\in\cT(Z^\nu;\tau)$ such that
$\sigma_{\min}(\cU_0(Z^\nu;T_\nu))\to0$.
The first bound gives $Z^\nu\to Z^*$, so \cref{lem:T_subset} yields
$T_\nu\in\cJ_s(x^*)$ for all large $\nu$. Since this family is finite,
we may pass to a subsequence with $T_\nu=T$.
Choose $P^\nu\in\mathcal O^p(A(Z^\nu))$. Even at repeated eigenvalues,
$\operatorname{dist}(P^\nu,\mathcal O^p(A^*))=O(\|A(Z^\nu)-A^*\|_F)$
\cite[Proposition~1]{feng2025quadratically}. Since $A(Z^\nu)\to A^*$,
compactness of the orthogonal group gives a further subsequence with
$P^\nu\to P\in\mathcal O^p(A^*)$.
The partition is fixed and the denominators in $\Xi$ stay bounded
away from zero. Hence \eqref{eq:V0_def} with $\cW=0$ gives
$\cV_0(A(Z^\nu))\to\cV_0(A^*)$ independently of the limiting basis.
By \eqref{eq:U_star}, $\cU_0(Z^\nu;T)\to\cU_0^*(T)$.
Continuity of $\sigma_{\min}$ would then give
$\sigma_{\min}(\cU_0^*(T))=0$, contradicting \cref{thm:nonsingularity}(i).
\end{proof}

Near $Z^*$, spectral correction fixes the spectral partition, but
$T_k$ may still change. The uniform bound \eqref{eq:uniform_bound}
lets us estimate the error independently of $T_k$.

\begin{theorem}\label{theo:alg-convergence}
Let $x^*$ be a strong $\tau$-Lagrangian stationary point with
multipliers $(\eps^*,W^*)$, where $\tau>0$. Assume RCN on $\Gamma^*$
and RW-SOC at $Z^*$. In \cref{algorithm:ASN} take $0<r<\rho_*$,
$\epsilon=0$, $\eta\ge0$ and $0<\mu\le1$.
Let $\widehat Z^0$ be sufficiently close to $Z^*$. At each step, choose any
$T_k\in\cT(Z^k;\tau)$. Then LSNC is well defined and the corrected iterates
$\{Z^k\}$ converge Q-superlinearly to $Z^*$.
If, in addition, $f,h,g$ have locally Lipschitz second derivatives
near $x^*$, then
\begin{equation}\label{eq:rate}
 \|Z^{k+1}-Z^*\|=O(\|Z^k-Z^*\|^{1+\mu}).
\end{equation}
In particular, the convergence is Q-quadratic when $\mu=1$.
\end{theorem}
\begin{proof}
By \cref{thm:stat_eq_equivalence}, \eqref{eq:common} holds.
Let $Z=\cP_r(\widehat Z)$, $T\in\cT(Z;\tau)$,
$U=\cU_0(Z;T)$ and $t=\|Z-Z^*\|$.
For $\widehat Z$ near $Z^*$, \cref{lem:T_subset,prop:nonsingularity_correction}
give $T\in\cT(Z^*;\tau)$ and $\|U^{-1}\|\le\kappa$.
Thus $F(Z^*;T)=0$. There are
$L_F>0$ and a nondecreasing function $\omega(t)\to0$ as $t\downarrow0$,
both independent of $T$, such that
\begin{equation}\label{eq:semi-neighborhood}
 \|F(Z;T)\|\le L_Ft,\qquad
 \|F(Z;T)-U(Z-Z^*)\|\le \omega(t)t .
\end{equation}
Indeed, $Z\mapsto\nabla_x L(Z)$ is $C^1$, so its linearization at $Z$
has remainder $o(t)$. If the data have locally Lipschitz second
derivatives, then $D(\nabla_x L)$ is locally Lipschitz and the
remainder is $O(t^2)$. For the projection term put
$v=A(Z)-A^*=DA(Z)(Z-Z^*)+O(t^2)$. Since $\|v\|_F=O(t)$ and
$\|\cV_0(A(Z))\|\le1$, \eqref{eq:strongsemi} at $A^*$ gives
\[
 \Pi_+(A(Z))-\Pi_+(A^*)-\cV_0(A(Z))DA(Z)(Z-Z^*)=O(t^2).
\]
The other terms have quadratic remainders. Taking the maximum over
the finitely many completions gives \eqref{eq:semi-neighborhood},
with $\omega(t)=O(t)$ under the Lipschitz assumption.

For small $t$, \eqref{eq:uniform_bound} and \eqref{eq:semi-neighborhood} give
$\|F(Z;T)\|\ge(\kappa^{-1}-\omega(t))t\ge t/(2\kappa)$.
The exact Newton step $-U^{-1}F(Z;T)$ satisfies the forcing rule.
For any direction $d$ satisfying this rule, let
$\widehat Z^+=Z+d$. We have
\[
 U(\widehat Z^+-Z^*)=(Ud+F(Z;T))-(F(Z;T)-U(Z-Z^*)).
\]
For any $\eta\ge0$, the forcing rule gives $\|Ud+F(Z;T)\|\le\|F(Z;T)\|^{1+\mu}$.
Using \eqref{eq:semi-neighborhood} and $\|U^{-1}\|\le\kappa$, we obtain
\begin{equation}\label{eq:con-b0}
 \|\widehat Z^+-Z^*\|\le\kappa\big[\omega(t)+L_F^{1+\mu}t^\mu\big]t .
\end{equation}
Choose $0<\delta<\delta_r$ so that these estimates hold for
$\|\widehat Z-Z^*\|<\delta/C_P$ and
$C_P\kappa[\omega(\delta)+L_F^{1+\mu}\delta^\mu]\le1/2$.
In this ball $t<\delta$ by \eqref{eq:uniform_bound}. Hence
$\|\widehat Z^+-Z^*\|\le t/(2C_P)$ and the next raw point remains
in the ball. Its correction satisfies
\[
 \|Z^+-Z^*\|\le C_P\kappa[\omega(t)+L_F^{1+\mu}t^\mu]t\le t/2 .
\]
By induction, LSNC is well defined and $Z^k\to Z^*$ whenever
$\|\widehat Z^0-Z^*\|<\delta/C_P$. Since $\mu>0$ and $\omega(t)\to0$, we obtain
$\|Z^+-Z^*\|=o(t)$, proving Q-superlinear convergence.
If $\omega(t)=O(t)$, then \eqref{eq:rate} follows since $\mu\le1$.
\end{proof}

\subsection{Product cones and partial sparsity}\label{sec:product_partial}
In some applications only the coordinates in $I\subseteq[N]$ are
subject to a budget, and the constraints consist of finitely many
blocks $G_b(x)\in\mathbb S_+^{p_b}$, including scalar inequalities.
Let $\|x_I\|_0\le s<|I|$. Use
$\widehat\Gamma=I^c\cup(\Gamma^*\cap I)$ and
$\widehat T=I^c\cup T_I$, where $T_I$ indexes the $s$ largest
magnitudes of $u(Z)_I$. Thus even zero coordinates outside $I$
retain their stationarity equations.

\begin{corollary}\label{cor:ex4_selected_transfer}
Let $Z^*$ satisfy strong $\tau$-Lagrangian stationarity for the
product problem. Assume RCN for the joint map $(h,(G_b)_b)$ on
$\R^N_{\widehat\Gamma}$ and RW-SOC at $Z^*$, using the sum of the
cone curvature terms in \eqref{eq:restricted_quadratic_form} and
all completions $\widehat T$ of $\widehat\Gamma$. Then the selected
matrices at the root are nonsingular. With blockwise correction
and $0<r<\min_b\rho_{*,b}$, where $\rho_{*,b}$ is the spectral gap
of the $b$th shifted block at $Z^*$, \eqref{eq:uniform_bound} holds.
Under the smoothness and algorithmic assumptions of
\cref{theo:alg-convergence}, the same local convergence
rates hold.
\end{corollary}
\begin{proof}
On $I^c$ projection is the identity, so $[\nabla_x L(Z^*)]_{I^c}=0$.
On $I$ we apply \cref{thm:stat_eq_equivalence,lem:T_subset} and
adjoin $I^c$ to each selected set. Every nearby $\widehat T$ then
contains $\widehat\Gamma$ and is admissible at the root, even if
some coordinates in $I^c$ vanish.
The $W_b$ vary independently, hence the blockwise choices of $\cV_0$
form a Bouligand element. In \eqref{eq:allU_energy} the block contributions
add. RW-SOC eliminates the common primal direction and joint RCN then
eliminates all multiplier directions. The spectral separation and the
first estimate in \eqref{eq:uniform_bound} hold simultaneously for
finitely many blocks in the product norm. Taking convergent
eigenbasis subsequences for all blocks in the proof of
\cref{prop:nonsingularity_correction} gives the inverse bound.
The estimates in \eqref{eq:semi-neighborhood}--\eqref{eq:con-b0}
then apply without change.
\end{proof}

\section{Numerical experiments}\label{sec:experiments}
We first compare LSNC with and without spectral correction. We then
vary the sparsity budget in matrix approximation and sensor activation.
Finally, we use continuous relaxations to initialize LSNC.

\subsection{Implementation and comparison methods}\label{sec:implementation}
We ran MATLAB R2025a on a single thread of a MacBook Air
(Apple M4, 16 GB). The tables and \cref{fig:coupled} give arithmetic
means over ten runs per setting, including timeouts. Times are in
seconds and include both stages of MALM+LSNC. We cap the displayed
times at 180.000 seconds after averaging.

In Tables~\ref{tab:matrix_set1_solvers}--\ref{tab:sensor_near_solvers}
we compare LSNC with the safeguarded
augmented Lagrangian method (SALM) \cite{jia2023salm} and inexact
penalty decomposition (IPD) \cite{kanzow2023ipd}. All three use
the same primal starts and a 180-second limit per run.
LSNC and SALM start with zero multipliers. IPD starts both variables
at the given point and returns the sparse one. Iter.\ counts Newton
steps for LSNC and outer iterations for SALM and IPD.

The default LSNC parameters are $r=0.1$ and $\tau=1$. We use
$r=0.05$ for channels and $\tau=0.1$ for sensors. LSNC stops at
$\|F_k\|\le10^{-10}$ or after 100 full steps. For matrix Set~1
and sensors, we tighten the tolerance to $10^{-12}$.
LSNC solves the reduced systems with MATLAB's \texttt{gmres}
in \cref{tab:matrix_set2_solvers} and \texttt{pcg} in the other four
tables. We check $\|\cU_k d^k+F_k\|/\|F_k\|$ after back-substitution.
In Example~\ref{ex:coupled} we factor the full sparse Newton matrix
directly.

SALM and IPD start with a penalty of one and increase it by a
factor of $1.1$. The upper limits are $10^8$ for SALM and $10^{12}$
for IPD. Both methods allow 1000 inner and 1000 outer iterations.
SALM uses spectral projected gradients with a nonmonotone window
of ten and a function tolerance of $10^{-12}$.
IPD uses L-BFGS with memory ten and a gradient tolerance of $10^{-10}$.
It stops the inner alternation when the penalty objective decreases
by less than $10^{-11}$. Both methods then check that the Frobenius
distance to the PSD cone is below $10^{-10}$. IPD applies this test
to the continuous variable and also requires the split variables
to agree to within $10^{-10}$ in norm.

For matrices and sensors, let $s^*=\|x^*\|_0$ and let
$\ell=|\{i:|x_i|>10^{-8}\}|$ count the active components of the
returned point $x$. The relative solution error and PSD violation are
\begin{equation}\label{eq:primal_tests}
 \mathrm{RSE}:=\frac{\|x-x^*\|}{\max\{1,\|x^*\|\}},\qquad
 v_{\rm PSD}:=\max\{0,-\lambda_{\min}(g(x))\}.
\end{equation}
For LSNC, $\sigma_k$ denotes the smallest singular value of the
final Newton matrix $\cU_k$.

\subsection{A coupled sparse nonlinear semidefinite program}\label{sec:rw_rate}
Let $f_0,g_0$ denote $f,g$ in Example~\ref{ex:selected_vs_all}.
We couple $m$ copies of this problem through the fifth coordinates
of adjacent blocks under a common sparsity budget.

\Needspace{10\baselineskip}
\begin{example}\label{ex:coupled}
For $N=5m$ write $x=(x^1,\ldots,x^m)$ with
$x^i=(1+a_i,1+b_i,1+c_i,u_i,v_i)$. Set $v_0=0$ and consider
\[
 \begin{aligned}
 \min_x\quad & \sum_{i=1}^m f_0(x^i)\\
 \text{subject to}\quad &
 g_0(x^i)+\tfrac12(v_i-v_{i-1}/4)^2E_{22}\succeq0,\quad i=1,\ldots,m,\\
 &\|x\|_0\le 4m .
 \end{aligned}
\]
At $a=b=c=u=v=0$, $W_i^*=-E_{33}$, the support has size $3m$.
Since the coupling has zero derivative and $(W_i^*)_{22}=0$, the
constraint derivative and $\cQ_*$ split as in Example~\ref{ex:selected_vs_all}.
Hence RCN holds on the support. On weak directions
$d_a+d_v=d_b=d_c+d_u=0$, so
$\cQ_*(d)=2\|d_a\|^2+\|d_b\|^2+\|d_c\|^2$ gives RW-SOC.
Increasing any single $v_i$ gives a critical direction of zero curvature,
so RS-SOSC fails.
\end{example}

We use the same starting points for $r=0.1$ and $r=0$ to isolate
the effect of spectral correction. We draw the $v_i$ independently from
$U[0.04,0.08]$ and add independent $\mathcal N(0,10^{-8})$ noise
to the other primal coordinates and to $\svec(W_i)$.
The system has order $11m$, and $T_k$ may change at each step.

Set $e_k=\|Z^k-Z^*\|/\sqrt m$. We stop at the first $K$ with
$\|F_K\|\le10^{-10}$.
\[
\setlength{\arraycolsep}{7pt}
\begin{array}{@{}rrrrrrr@{}}
\toprule
 &\multicolumn{3}{c}{\text{With correction}}&
  \multicolumn{3}{c}{\text{Without correction}}\\
\cmidrule(lr){2-4}\cmidrule(l){5-7}
 N & K & e_K & \|F_K\| & K & e_K & \|F_K\|\\
\midrule
500 & 3 & \sci{1.71}{-13} & \sci{1.10}{-12} & 15 & \sci{1.39}{-4} & \sci{3.20}{-11} \\
5000 & 3 & \sci{1.40}{-13} & \sci{2.88}{-12} & 16 & \sci{9.29}{-5} & \sci{3.04}{-11} \\
25000 & 3 & \sci{1.38}{-13} & \sci{6.32}{-12} & 16 & \sci{9.29}{-5} & \sci{6.78}{-11} \\
\bottomrule
\end{array}
\]
At all three sizes, LSNC averaged three Newton steps with spectral
correction and 15~or~16 without it.

\begin{figure}[htbp]
\centering
\includegraphics[width=.865\linewidth]{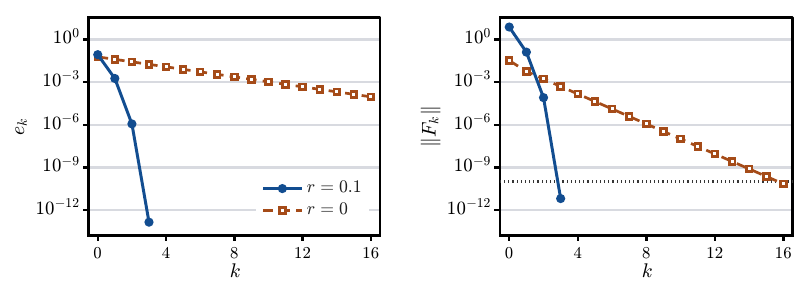}
\caption{Error and residual at $N=25000$ with ($r=0.1$) and without
($r=0$) spectral correction. The dotted line marks the stopping tolerance.}
\label{fig:coupled}
\end{figure}

Without correction, $\|F_k\|$ decreased much faster than $e_k$
(\cref{fig:coupled}). At~$N{=}25000$, the mean normalized error was
still $9.29\times10^{-5}$ when the residual first met the $10^{-10}$
tolerance. With correction, the same stopping rule gave a mean
error~of~$1.38\times10^{-13}$.
\FloatBarrier

\subsection{Sparse matrix approximation}\label{ex:matrix_approximation}
Nearest correlation matrix problems impose a unit diagonal on a PSD
approximation \cite{higham2002nearest,qi2011augmented}. Here we
impose a cardinality budget and approximate a symmetric matrix $\Sigma$ by solving
\begin{equation}\label{eq:degenerate_prob}
 \min_{X\in\mathbb S^n}\ \tfrac12\|X-\Sigma\|_F^2
 \quad\text{subject to}\quad X\succeq0,\quad \|\svec(X)\|_0\le s .
\end{equation}
Here $x=\svec(X)$ stacks one triangle and scales off-diagonal entries
by $\sqrt2$, so $\|x\|=\|X\|_F$. In both examples $\Sigma=X^*+W^*$
and $X^*=\Pi_+(\Sigma)$ is feasible at either budget.

\begin{example}[Set 1. Dense perturbations]\label{ex:matrix_one}
Draw the entries of $u\in\R^3$ independently from $U[0.9,1.1]$ and
put $v=\sqrt2(u_2,-u_1,0)^\top/(u_1^2+u_2^2)^{1/2}$. Set
\[
 X^*=\Diag(uu^\top,2I_{n-3}),\qquad
 W^*=-\Diag(vv^\top,0_{n-3}),\qquad s^*=n+3 .
\]
For $s=s^*$ and $s=s_+=3n/2$ we use the same starting matrix
$X^0=X^*+5D/\|D\|_F$, where $D$ is a symmetrized standard Gaussian
matrix.
\end{example}

Eliminating the selected coordinates leaves $n(n+1)/2-s$ unknowns
in the reduced Newton system.

\begin{table}[htbp]
\centering
\caption{Matrix Set~1 with $s^*=n+3$ and $s_+=3n/2$.
For LSNC, $\sigma_k$ rounds to $0.4370$ throughout.}
\label{tab:matrix_set1_solvers}
\footnotesize
\setlength{\tabcolsep}{1.2pt}
\begin{tabular*}{\linewidth}{@{\extracolsep{\fill}}rlrrrrr@{\hspace{7pt}}rrrrr@{}}
\toprule
 & & \multicolumn{5}{c}{$s=s^*$} & \multicolumn{5}{c}{$s=s_+$}\\
\cmidrule(lr){3-7}\cmidrule(l){8-12}
$n$ & Solver & $\ell$ & Iter. & RSE & $v_{\rm PSD}$ & Time (s)
 & $\ell$ & Iter. & RSE & $v_{\rm PSD}$ & Time (s)\\
\midrule
100 & LSNC & 103 & 5 & \sci{9.24}{-16} & \sci{3.28}{-16} & 0.022 & 103 & 5 & \sci{8.40}{-16} & \sci{1.77}{-16} & 0.024 \\
 & SALM & 103 & 20.6 & \sci{8.52}{-17} & \sci{1.17}{-15} & 0.216 & 103 & 20 & \sci{1.45}{-16} & \sci{9.53}{-16} & 0.220 \\
 & IPD & 103 & 251 & \sci{5.00}{-12} & \sci{9.97}{-11} & 15.661 & 103 & 251 & \sci{5.00}{-12} & \sci{9.97}{-11} & 15.763 \\
\addlinespace
400 & LSNC & 403 & 5 & \sci{8.31}{-16} & \sci{4.45}{-16} & 0.267 & 403 & 4 & \sci{1.45}{-15} & \sci{2.93}{-14} & 0.242 \\
 & SALM & 403 & 20.5 & \sci{1.21}{-16} & \sci{4.27}{-15} & 4.960 & 403 & 19.9 & \sci{1.48}{-16} & \sci{5.40}{-15} & 7.818 \\
 & IPD & 403 & 95.8 & \sci{6.17}{-6} & \sci{2.46}{-4} & 180.000 & 403 & 71.6 & \sci{6.27}{-5} & \sci{2.50}{-3} & 180.000 \\
\addlinespace
700 & LSNC & 703 & 4 & \sci{3.68}{-15} & \sci{1.81}{-13} & 0.925 & 703 & 4 & \sci{1.14}{-15} & \sci{3.87}{-15} & 1.011 \\
 & SALM & 703 & 19.7 & \sci{9.41}{-17} & \sci{1.23}{-15} & 25.683 & 703 & 20 & \sci{9.97}{-17} & \sci{1.24}{-15} & 36.922 \\
 & IPD & 703 & 22 & \sci{4.61}{-3} & \sci{2.44}{-1} & 180.000 & 703 & 22.9 & \sci{4.28}{-3} & \sci{2.26}{-1} & 180.000 \\
\addlinespace
1000 & LSNC & 1003 & 4 & \sci{1.39}{-15} & \sci{2.82}{-14} & 2.151 & 1003 & 4 & \sci{1.13}{-15} & \sci{7.12}{-16} & 2.351 \\
 & SALM & 1003 & 19.9 & \sci{1.04}{-16} & \sci{1.68}{-15} & 68.567 & 1003 & 19.2 & \sci{9.04}{-17} & \sci{3.22}{-15} & 90.448 \\
 & IPD & 1003 & 10.4 & \sci{9.39}{-3} & \sci{5.94}{-1} & 180.000 & 1003 & 10.1 & \sci{9.65}{-3} & \sci{6.10}{-1} & 180.000 \\
\bottomrule
\end{tabular*}
\end{table}

\FloatBarrier
In \cref{tab:matrix_set1_solvers}, all three methods give $\ell=s^*$
at both budgets. For LSNC
and SALM, the RSE stays below $4\times10^{-15}$ and $v_{\rm PSD}$
below $2\times10^{-13}$. For IPD at $s_+$, $v_{\rm PSD}$ rises
from $9.97\times10^{-11}$ at $n=100$ to $0.610$ at $n=1000$.

LSNC takes four to five Newton steps. It is faster than SALM at
each size and budget. At $n=1000$ and $s=3n/2$, LSNC takes
2.351 seconds and SALM takes 90.448 seconds.

For the larger matrices in Set~2, we use a connected sparsity pattern
and perturb only $O(n)$ entries.

\begin{example}[Set 2. Connected sparse matrices]\label{sec:set2}
Let $C=\operatorname{tridiag}(-1,3,-1)$ have order $n-2$ and define
$Bx=((x_1+x_2+x_3)/\sqrt3,x_4,\ldots,x_n)^\top$. Set
\[
 X^*=B^\top C B,\qquad W^*=-ww^\top,\qquad w=(e_1-e_2)/\sqrt2 .
\]
The first three vertices form a clique and each joins vertex 4.
The other edges form a path from 4 to $n$. We take $s=s^*=2n+2$
or $s=s_+=\lceil1.25s^*\rceil$.
Draw $n$ ordered index pairs uniformly with replacement. Place
independent standard normal weights at these pairs and at the six
lower triangular positions of the leading $3\times3$ block. Sum
repeated entries to obtain $D_0$ and set
$X^0=X^*+0.02(D_0+D_0^\top)/\|D_0+D_0^\top\|_F$.
\end{example}

All three methods use the same routine at both budgets. It selects the $s$ largest
$\svec$ entries in magnitude from a sparse matrix plus a low-rank term.
Ties are broken by increasing coordinate index.
LSNC uses the two lowest eigenpairs of the shifted matrix to reduce
the Newton system to at most $n+3$ unknowns in these tests.

\begin{table}[htbp]
\centering
\caption{Connected matrix Set~2 with $s^*=2n+2$ and $s_+=\lceil1.25s^*\rceil$.}
\label{tab:matrix_set2_solvers}
\footnotesize
\setlength{\tabcolsep}{1.2pt}
\begin{tabular*}{\linewidth}{@{\extracolsep{\fill}}rlrrrrr@{\hspace{7pt}}rrrrr@{}}
\toprule
 & & \multicolumn{5}{c}{$s=s^*$} & \multicolumn{5}{c}{$s=s_+$}\\
\cmidrule(lr){3-7}\cmidrule(l){8-12}
$n$ & Solver & $\ell$ & Iter. & RSE & $v_{\rm PSD}$ & Time (s)
 & $\ell$ & Iter. & RSE & $v_{\rm PSD}$ & Time (s)\\
\midrule
10000 & LSNC & 20002 & 2.9 & \sci{2.57}{-14} & \sci{7.93}{-12} & 0.190 & 20002 & 2 & \sci{2.20}{-18} & \sci{1.29}{-16} & 0.166 \\
 & SALM & 20002 & 20.1 & \sci{5.50}{-18} & \sci{1.23}{-15} & 4.948 & 20002 & 20.2 & \sci{4.14}{-18} & \sci{6.89}{-16} & 6.043 \\
 & IPD & 20002 & 20.2 & \sci{4.26}{-4} & \sci{1.41}{-1} & 180.000 & 20002 & 20.1 & \sci{4.27}{-4} & \sci{1.42}{-1} & 180.000 \\
\addlinespace
30000 & LSNC & 60002 & 2.9 & \sci{1.02}{-14} & \sci{5.27}{-12} & 0.465 & 60002 & 2 & \sci{1.42}{-18} & \sci{2.97}{-16} & 0.428 \\
 & SALM & 60002 & 19.5 & \sci{5.94}{-18} & \sci{2.84}{-15} & 12.971 & 60002 & 18.6 & \sci{4.03}{-18} & \sci{1.68}{-15} & 15.887 \\
 & IPD & 60002 & 9.3 & \sci{5.48}{-4} & \sci{3.15}{-1} & 180.000 & 60002 & 9.1 & \sci{5.57}{-4} & \sci{3.20}{-1} & 180.000 \\
\addlinespace
50000 & LSNC & 100002 & 3 & \sci{1.09}{-18} & \sci{5.35}{-16} & 0.870 & 100002 & 2 & \sci{9.29}{-19} & \sci{2.90}{-16} & 0.720 \\
 & SALM & 100002 & 19.8 & \sci{3.81}{-18} & \sci{4.72}{-16} & 23.591 & 100002 & 19.6 & \sci{3.32}{-18} & \sci{1.50}{-15} & 30.266 \\
 & IPD & 100002 & 6.3 & \sci{5.17}{-4} & \sci{3.84}{-1} & 180.000 & 100002 & 6.2 & \sci{5.15}{-4} & \sci{3.82}{-1} & 180.000 \\
\addlinespace
100000 & LSNC & 200002 & 2.9 & \sci{7.24}{-15} & \sci{6.85}{-12} & 1.757 & 200002 & 2 & \sci{6.54}{-19} & \sci{2.87}{-16} & 1.505 \\
 & SALM & 200002 & 20 & \sci{2.12}{-18} & \sci{7.83}{-16} & 47.748 & 200002 & 19.4 & \sci{2.24}{-18} & \sci{6.99}{-16} & 60.943 \\
 & IPD & 200002 & 4 & \sci{4.09}{-4} & \sci{4.29}{-1} & 180.000 & 200002 & 4 & \sci{4.13}{-4} & \sci{4.33}{-1} & 180.000 \\
\bottomrule
\end{tabular*}
\par\smallskip
\begin{minipage}{\linewidth}\footnotesize
For LSNC, we fix the final index set $T_k$ and estimate the smallest
singular value of $\cU_0(Z^*;T_k)$ at the reference pair by bisection
with a banded Cholesky test. At $s^*$, all estimates $\widehat\sigma_k$
round to $0.4370$. At $s_+$, the estimates in increasing order of $n$
are $0.4387$, $0.4377$, $0.4377$ and $0.4375$.
\end{minipage}
\end{table}

Increasing the budget from $s^*$ to $s_+$ shortened the mean running
time of LSNC only at $n=400$ in Set~1, but at all four sizes in Set~2
(Tables~\ref{tab:matrix_set1_solvers} and~\ref{tab:matrix_set2_solvers}).
In Set~2 the mean number of Newton steps fell from $2.9$--$3.0$ to $2$.
LSNC took about 8\%--17\% less time at the larger budget, whereas
SALM took about 22\%--28\% more.

As in Set~1, all three methods give $\ell=s^*$ at both budgets.
For LSNC and SALM, both the RSE and $v_{\rm PSD}$ are below
$10^{-10}$. For IPD, $v_{\rm PSD}$ ranges from $0.141$ to $0.433$.

\FloatBarrier
\Needspace{9\baselineskip}
\subsection{Nonlinear sensor activation}\label{ex:modal_sensor}
\begingroup
\emergencystretch=1em
We select at most $s$ sensors subject to a lower bound on the
information matrix \cite{joshi2009sensor}. Each sensor has a
saturating response $\phi(t)=t^2/(1+t^2)$. The problem is
\begin{equation}\label{eq:modal_sensor_problem}
 \begin{aligned}
 \min_{x\in\R^N}\quad & \sum_{i=1}^N
       \big(\tfrac{\mu_i}2 x_i^2+\tfrac{c_i}4 x_i^4\big)\\
 \text{subject to}\quad &
 g(x):=J_0+\sum_{i=1}^N\phi(x_i)a_i a_i^\top-\kappa I_8\succeq0,\quad
 \|x\|_0\le s .
 \end{aligned}
\end{equation}

\endgroup

\Needspace{10\baselineskip}
\begin{example}[Sensor locations and activation levels]\label{ex:sensor_data}
At location $t_i=(i-\tfrac12)/N$ set
$(a_i)_j=\sqrt2\sin(j\pi t_i)/(0.8+0.4t_i)$ for $j=1,\ldots,8$.
Keep the indices $i$ with $|(a_i)_8|>0.2\max_j|(a_j)_8|$. Sort them by location and
form $s^*=\max\{12,\lceil\sqrt N\rceil\}$ consecutive groups of nearly equal size.
Draw one index uniformly from each group to form $S_*$ and let $x^*$ be
its indicator. Set
\[
 \begin{aligned}
 G^*&=\Diag(3,2.6,2.2,1.8,1.4,1,0,0), & W^*&=-4e_8e_8^\top,\\
 M&=\tfrac12\sum_{i\in S_*}a_i a_i^\top, &
 \kappa&=1+\lambda_{\max}(M-G^*) .
 \end{aligned}
\]
We take $J_0=\kappa I_8+G^*-M$. With $b_i=(a_i)_8^2$ we set
$(\mu_i,c_i)=(b_i,b_i)$ on $S_*$ and $(1+8b_i,1)$ elsewhere.
We use $(x^*,W^*)$ as the reference pair.
\end{example}

We form $x^0$ by adding a Gaussian perturbation of norm $0.01$
to $x^*$. We use this point at both budgets. LSNC applies the constraint
derivative and its adjoint without storing a $36\times N$ Jacobian.
Matrix--vector products in the reduced system involve only the
sensors in $T_k$.

\begingroup
\setlength{\intextsep}{7pt}
\setlength{\abovecaptionskip}{2pt}
\begin{table}[htbp]
\centering
\caption{Sensor activation with $s^*=\lceil\sqrt N\rceil$ and
$s_+=\lceil1.25s^*\rceil$.}
\label{tab:sensor_near_solvers}
\footnotesize
\setlength{\tabcolsep}{1.2pt}
\begin{tabular*}{\linewidth}{@{\extracolsep{\fill}}rlrrrrr@{\hspace{7pt}}rrrrr@{}}
\toprule
 & & \multicolumn{5}{c}{$s=s^*$} & \multicolumn{5}{c}{$s=s_+$}\\
\cmidrule(lr){3-7}\cmidrule(l){8-12}
$N$ & Solver & $\ell$ & Iter. & RSE & $v_{\rm PSD}$ & Time (s)
 & $\ell$ & Iter. & RSE & $v_{\rm PSD}$ & Time (s)\\
\midrule
1000 & LSNC & 32 & 4.1 & \sci{2.27}{-15} & \sci{1.46}{-14} & 0.028 & 32 & 4.2 & \sci{7.38}{-15} & \sci{1.78}{-15} & 0.025 \\
 & SALM & 32 & 43.3 & \sci{6.12}{-2} & 0 & 7.013 & 32 & 41.9 & \sci{6.12}{-2} & 0 & 7.498 \\
 & IPD & 32 & 258 & \sci{4.19}{-5} & \sci{9.27}{-11} & 26.076 & 40 & 20.2 & \sci{5.72}{-2} & \sci{5.55}{-1} & 3.671 \\
\addlinespace
5000 & LSNC & 71 & 4.6 & \sci{2.54}{-15} & \sci{2.11}{-14} & 0.018 & 71 & 4.6 & \sci{5.66}{-15} & \sci{1.38}{-14} & 0.018 \\
 & SALM & 71 & 21.2 & \sci{6.26}{-8} & 0 & 17.696 & 71 & 21.6 & \sci{7.00}{-8} & 0 & 28.007 \\
 & IPD & 71 & 258 & \sci{3.33}{-5} & \sci{9.23}{-11} & 71.045 & 87 & 13.4 & \sci{4.21}{-2} & \sci{1.07}{0} & 12.625 \\
\addlinespace
10000 & LSNC & 100 & 4.5 & \sci{1.69}{-15} & \sci{1.82}{-14} & 0.025 & 100 & 4.5 & \sci{3.17}{-15} & \sci{1.07}{-14} & 0.026 \\
 & SALM & 100 & 17 & \sci{7.27}{-8} & 0 & 42.524 & 100 & 16.1 & \sci{1.21}{-7} & 0 & 75.948 \\
 & IPD & 100 & 258 & \sci{3.84}{-5} & \sci{9.23}{-11} & 129.279 & 114.4 & 106.1 & \sci{2.93}{-2} & \sci{1.03}{0} & 83.009 \\
\addlinespace
50000 & LSNC & 224 & 4.9 & \sci{1.49}{-15} & \sci{3.02}{-14} & 0.070 & 224 & 5.1 & \sci{1.49}{-15} & \sci{2.30}{-14} & 0.076 \\
 & SALM & 224 & 11.2 & \sci{2.67}{-7} & \sci{8.84}{-6} & 112.809 & 224 & 11.9 & \sci{3.77}{-8} & 0 & 124.837 \\
 & IPD & 224 & 54.9 & \sci{3.37}{-4} & \sci{2.38}{-2} & 180.000 & 224 & 54.2 & \sci{3.68}{-4} & \sci{2.57}{-2} & 180.000 \\
\addlinespace
100000 & LSNC & 317 & 6 & \sci{2.64}{-15} & \sci{6.31}{-14} & 0.149 & 317 & 5.4 & \sci{2.65}{-15} & \sci{1.15}{-13} & 0.142 \\
 & SALM & 317 & 5.3 & \sci{1.53}{-4} & \sci{7.53}{-3} & 179.637 & 317 & 5.9 & \sci{1.41}{-4} & \sci{7.21}{-3} & 179.349 \\
 & IPD & 317 & 36.1 & \sci{1.44}{-3} & \sci{1.43}{-1} & 180.000 & 317 & 36.1 & \sci{1.43}{-3} & \sci{1.43}{-1} & 180.000 \\
\bottomrule
\end{tabular*}
\par\smallskip
\begin{minipage}{\linewidth}\footnotesize
For LSNC, $\sigma_k$ agrees to four decimal places at the two budgets.
The values are $0.2320$, $0.1689$, $0.1410$, $0.1108$ and $0.0928$ in order of increasing $N$.
\end{minipage}
\end{table}
\endgroup

In \cref{tab:sensor_near_solvers}, LSNC and SALM give $\ell=s^*$
at both budgets. IPD also gives $\ell=s^*$ at the smaller budget.
At $s_+$, IPD activates more sensors for $N\le10000$. For example,
at $N=5000$, $\ell$ rises from $71$ to $87$ and the RSE increases
from $3.33\times10^{-5}$ to $4.21\times10^{-2}$.

\Needspace{2\baselineskip}
LSNC had the smallest RSE and ran fastest at every size and budget.
It averaged $4.1$--$6.0$ Newton steps. At $N=100000$, the mean time
was below 0.15 seconds at both~budgets.

\FloatBarrier
\subsection{Initialization by an augmented Lagrangian method}
\label{sec:product_applications}
The preceding tests used starting points close to a known reference
solution. Here we obtain a starting point for LSNC by applying the
modified augmented Lagrangian method (MALM)~\cite[Algorithm~2]{wu2013nonconvex}
to the problem without the sparsity constraint.

We use sparse variants of Problems~3 and~4 in \cite{wu2013nonconvex}.
We either continue MALM on the relaxation or switch to LSNC on the
sparse problem (MALM+LSNC). Both approaches use the same data and
starting point, with a total time limit of 180 seconds per run.

\paragraph{MALM settings}
Let $G=(G_b)_b$ collect the matrix constraints and $\alpha,\beta$
denote the bound multipliers. We initialize every entry of the cone and equality
multipliers to one. At iteration $j$, with incoming multipliers
$\Lambda^{\rm in},\nu^{\rm in}$ and penalty $c_j$, we set
\[
 \Lambda=\Pi_+(\Lambda^{\rm in}-c_jG(z)),\quad
 \nu=\nu^{\rm in}+c_j h(z),\quad
 \sigma_j^{\rm M}=\max\{\|\Lambda-\Lambda^{\rm in}\|/c_j,\|h(z)\|_\infty\}.
\]
We set $c_1=\sigma_0^{\rm M}=1$. If
$\sigma_j^{\rm M}>\sigma_{j-1}^{\rm M}/4$, we increase the penalty
tenfold, up to $10^{12}$. We update the cone multiplier only if
$\|\Lambda\|\le10^7$ and clip $\nu$ componentwise to $[-10^7,10^7]$.
For the continuous relaxation, MALM stops when
$\sigma_j^{\rm M}\le\epsilon_{\rm M}=10^{-10}$ or after 100 outer
iterations, subject to the time limit.

For bounds $\underline z\le z\le\overline z$, let
\[
 \begin{aligned}
 g_L&=\nabla f(z)-DG(z)^*\Lambda+Dh(z)^*\nu-\alpha+\beta,\\
 b_L&=(\min\{z-\underline z,\alpha\},\min\{\overline z-z,\beta\}),
 \end{aligned}
\]
with componentwise minima for finite bounds. Both residual norms
must be at most $\max\{10^{-12},\min\{10^{-3},2^{-j}\}\}$.
We use \texttt{fmincon} with analytic gradients and at most 300
iterations, switching from the reflective trust-region method to
SQP for small steps.

\Needspace{6\baselineskip}
\paragraph{Switch to LSNC}
We monitor the optimality residual of the relaxation and the distance
to the sparsity set. For $v=z_I$, let $\mathcal H_s(v)$ keep the
$s$ largest entries of $v$ in magnitude and set the rest to zero.
We allow up to 30 MALM outer iterations and switch at the first
accepted point satisfying
\begin{equation}\label{eq:applications_handoff}
 \begin{aligned}
 \mathcal R_{\rm c}
 &:=\|(g_L,h(z),b_L,G(z)-\Pi_+(G(z)-\Lambda))\|\le10^{-3},\\
 &\hspace{12mm}\|v-\mathcal H_s(v)\|/(1+\|v\|)\le10^{-2}.
 \end{aligned}
\end{equation}
We pass the full vector $z$ to LSNC and set $\widehat\eps^0=\nu$
and $\widehat W_b^0=-\Lambda_b$. The thresholded vector enters
only the switching test.

In \cref{tab:channel_comparison,tab:box_comparison}, $\ell$ counts
the entries of the final vector $v$ with magnitude above $10^{-8}$.
We use $v=y$ for the channel problem and $v=x$ for the box problems.
For MALM, Iter.\ counts outer iterations. For MALM+LSNC, $i+j$
denotes $i$ MALM outer iterations followed by $j$ Newton steps.

\Needspace{12\baselineskip}
\subsubsection{Gaussian-channel capacity}\label{ex:channel_capacity}
We allocate power to at most $s$ parallel channels
\cite{ha2018subchannel} to maximize their total capacity in the
presence of crosstalk \cite[section~2.6]{vandenberghe1998maxdet}.
Channel $i$ receives power $p_i=y_i^2$. The total power is $nP$,
where $P>0$. For positive $r_i$ and $a_i$, the problem is
\begin{equation}\label{eq:ex4_reduced}
 \begin{aligned}
 \min_{y,t\in\R^n}\quad&-\tfrac12\sum_{i=1}^n\log(1+t_i)\\
 \text{subject to}\quad&
 G_i(y,t)=
 \begin{bmatrix}1-a_i t_i&\sqrt{r_i}\\
                 \sqrt{r_i}&a_i y_i^2+r_i\end{bmatrix}
 \succeq0,\quad 1\le i\le n,\\
 &h(y,t)=\tfrac1n\sum_i y_i^2-P=0,\qquad \|y\|_0\le s .
 \end{aligned}
\end{equation}
For fixed $p_i$, the matrix inequality reduces to
$t_i\le p_i/(r_i+a_ip_i)$. The objective decreases in $t_i$, so
this bound is tight at an optimum. Only $y$ is subject to the
sparsity budget. To keep the logarithm well defined, MALM imposes
the bound $t_i\ge-1+10^{-8}$.

\begin{example}[Sparse optimal power allocation]\label{ex:sparse_power}
Take $P=0.01$ and $s^*=n/5$. Choose a uniform random set $S_*$ of
size $s^*$. For $i\in S_*$ draw independent $\xi_i\sim U[0.9,1.1]$
and set
\[
 p_i^*=\frac{nP\xi_i}{\sum_{j\in S_*}\xi_j},\qquad
 r_i=0.4,\qquad
 a_i=\frac{\sqrt{(p_i^*)^2+2r_i}-p_i^*-2r_i}{2p_i^*}.
\]
Elsewhere set $p_i^*=0$ and draw $r_i\sim U[0.8,1]$ and
$a_i\sim U[0.1,0.9]$ independently. We use $p^*$ as the reference allocation for
$s=n/5$ and $s=3n/10$. We start with $p_i^0=nP u_i/\sum_j u_j$ for
independent $u_i\sim U[0.5,1.5]$ and take $y_i^0=\sqrt{p_i^0}$ and
$t_i^0=p_i^0/(r_i+a_i p_i^0)$. We measure the relative power error
by $E_{\rm pow}=\|p-p^*\|/\|p^*\|$.
\end{example}

\begin{table}[htbp]
\centering
\caption{Gaussian channels ($P=0.01$, $\epsilon_{\rm M}=10^{-10}$).}
\label{tab:channel_comparison}
\footnotesize
\setlength{\tabcolsep}{1.2pt}
\begin{tabular*}{\linewidth}{@{\extracolsep{\fill}}rrrrr@{\hspace{6pt}}rrrr@{\hspace{6pt}}rrrr@{}}
\toprule
 & \multicolumn{4}{c}{MALM (continuous)}
 & \multicolumn{4}{c}{MALM+LSNC ($s=n/5$)}
 & \multicolumn{4}{c}{MALM+LSNC ($s=3n/10$)}\\
\cmidrule(lr){2-5}\cmidrule(lr){6-9}\cmidrule(l){10-13}
$n$ & $\ell$ & Iter. & $E_{\rm pow}$ & Time
 & $\ell$ & Iter. & $E_{\rm pow}$ & Time & $\ell$ & Iter. & $E_{\rm pow}$ & Time\\
\midrule
10 & 2 & 17.1 & \sci{3.718}{-7} & 0.112 & 2 & $7{+}3$ & \sci{2.439}{-15} & 0.075 & 2 & $7{+}3$ & \sci{2.149}{-15} & 0.073 \\
20 & 4 & 14.5 & \sci{9.812}{-6} & 0.127 & 4 & $7.9{+}2$ & \sci{3.166}{-11} & 0.109 & 4 & $7.9{+}2$ & \sci{3.166}{-11} & 0.110 \\
40 & 8 & 15.1 & \sci{4.328}{-6} & 0.304 & 8 & $7{+}3$ & \sci{5.222}{-15} & 0.274 & 8 & $7{+}3$ & \sci{4.940}{-15} & 0.268 \\
80 & 16 & 16.7 & \sci{6.798}{-7} & 0.938 & 16 & $8{+}3$ & \sci{3.042}{-15} & 0.799 & 16 & $8{+}3$ & \sci{2.900}{-15} & 0.820 \\
100 & 20 & 17.2 & \sci{7.190}{-7} & 1.425 & 20 & $8{+}3$ & \sci{2.619}{-15} & 1.183 & 20 & $8{+}3$ & \sci{2.629}{-15} & 1.204 \\
120 & 24 & 17.8 & \sci{4.578}{-7} & 2.449 & 24 & $8{+}3$ & \sci{3.395}{-15} & 2.055 & 24 & $8{+}3$ & \sci{3.478}{-15} & 2.085 \\
160 & 32 & 16 & \sci{5.489}{-7} & 4.547 & 32 & $8{+}3$ & \sci{1.885}{-13} & 3.846 & 32 & $8{+}3$ & \sci{1.885}{-13} & 3.884 \\
200 & 40 & 15 & \sci{3.843}{-7} & 6.799 & 40 & $9{+}2$ & \sci{1.294}{-11} & 6.146 & 40 & $9{+}2$ & \sci{1.294}{-11} & 6.208 \\
\bottomrule
\end{tabular*}
\end{table}

In \cref{tab:channel_comparison}, MALM gives $\ell=n/5$ at every
size even without the sparsity constraint. MALM+LSNC returns the
same number of active channels at both budgets. It also reduces
the relative power error and the total running time.

At $n=200$, MALM alone took 15 outer iterations on average. With
either budget, we switched after nine outer iterations and took two
Newton steps. The final relative power error averaged
$3.843\times10^{-7}$ for MALM alone and $1.294\times10^{-11}$ for~MALM+LSNC.

\FloatBarrier
\Needspace{13\baselineskip}
\subsubsection{Box-constrained quadratic SDPs}\label{ex:box_quadratic_sdp}
We consider two families of quadratic SDPs of the form
\begin{equation}\label{eq:ex5_original}
 \begin{aligned}
 \min_{x\in\R^n}\quad &\tfrac12 x^\top Qx+c^\top x\\
 \text{subject to}\quad &G(x)=A_0+\sum_i x_i A_i\succeq0,\qquad
             -\mathbf1\le x\le\mathbf1,\quad \|x\|_0\le s ,
 \end{aligned}
\end{equation}
where $A_i\in\mathbb S^m$. LSNC treats the lower and upper slacks
as $2n$ scalar PSD blocks with incoming multipliers $-\alpha$ and
$-\beta$. We draw the initial coordinates independently from
$U[-0.5,0.5]$.

\begin{example}[Positive definite and indefinite Hessians]\label{ex:box_data}
On a uniform random set of size $s^*=n/5$, set
$x_i^*=-0.4\xi_i$ with independent $\xi_i\sim U[0.9,1.1]$, and set
the remaining entries to zero. Draw $v_i\sim N(0,I_m/m)$ independently
and put $A_i=v_i v_i^\top$. Let $U=[u_1,\ldots,u_m]$ be the
orthogonal factor of a standard Gaussian matrix with positive diagonal
in the triangular factor. For independent $g_i\sim U[1,3]$, define
\[
 G^*=U\Diag(g_1,\ldots,g_{m-2},0,0)U^\top,\qquad
 A_0=G^*-\sum_i x_i^* A_i .
\]
For $b_i=(u_m^\top v_i)^2$ set $c=-Qx^*+\omega b$. In Set~1, take
$Q=I+R^\top R/n$ and $\omega=1$, where $R$ is an $n\times n$ standard
Gaussian matrix. In Set~2, take $Q=I-\gamma bb^\top$ and
$\omega=1+\gamma b^\top(\mathbf1-x^*)$ with $\gamma=2/\|b\|^2$.
For both sets we take $s=n/5$ and $s=3n/10$ and measure the
relative error $E_x=\|x-x^*\|/\|x^*\|$.
\end{example}

\begin{table}[htbp]
\centering
\caption{Box-constrained quadratic SDPs ($\epsilon_{\rm M}=10^{-10}$).}
\label{tab:box_comparison}
\footnotesize
\setlength{\tabcolsep}{1.2pt}
\begin{tabular*}{\linewidth}{@{\extracolsep{\fill}}rrrrr@{\hspace{6pt}}rrrr@{\hspace{6pt}}rrrr@{}}
\toprule
 & \multicolumn{4}{c}{MALM (continuous)}
 & \multicolumn{4}{c}{MALM+LSNC ($s=n/5$)}
 & \multicolumn{4}{c}{MALM+LSNC ($s=3n/10$)}\\
\cmidrule(lr){2-5}\cmidrule(lr){6-9}\cmidrule(l){10-13}
$(n,m)$ & $\ell$ & Iter. & $E_x$ & Time
 & $\ell$ & Iter. & $E_x$ & Time & $\ell$ & Iter. & $E_x$ & Time\\
\midrule
\multicolumn{13}{@{}l}{\emph{Set 1. Positive definite $Q$}}\\
(30,20) & 28 & 14.7 & \sci{2.488}{-6} & 0.125 & 6 & $4.6{+}2.3$ & \sci{3.428}{-12} & 0.067 & 6 & $4.6{+}2.1$ & \sci{5.058}{-12} & 0.068 \\
(50,30) & 46.7 & 14.6 & \sci{1.392}{-6} & 0.357 & 10 & $5{+}2.2$ & \sci{6.012}{-12} & 0.185 & 10 & $5{+}2.2$ & \sci{4.247}{-12} & 0.187 \\
(100,50) & 74.8 & 15 & \sci{4.799}{-7} & 2.243 & 20 & $4.9{+}2.5$ & \sci{3.753}{-12} & 1.445 & 20 & $4.9{+}2.5$ & \sci{2.191}{-12} & 1.442 \\
(120,60) & 103.8 & 15 & \sci{5.350}{-7} & 3.162 & 24 & $5.1{+}2.2$ & \sci{4.813}{-12} & 2.012 & 24 & $5.1{+}2.2$ & \sci{2.190}{-12} & 1.991 \\
(150,70) & 116.7 & 14.6 & \sci{5.384}{-7} & 5.373 & 30 & $5.3{+}2.6$ & \sci{2.094}{-12} & 3.127 & 30 & $5.3{+}2.6$ & \sci{1.509}{-12} & 3.136 \\
(180,90) & 128.3 & 14.5 & \sci{4.752}{-7} & 10.986 & 36 & $5.4{+}2.4$ & \sci{3.855}{-12} & 6.777 & 36 & $5.4{+}2.4$ & \sci{2.732}{-12} & 6.796 \\
\midrule
\multicolumn{13}{@{}l}{\emph{Set 2. Indefinite $Q$}}\\
(30,20) & 27.7 & 15.5 & \sci{1.021}{-6} & 0.120 & 6 & $5.7{+}2.1$ & \sci{7.750}{-12} & 0.078 & 6 & $5.7{+}2$ & \sci{3.547}{-12} & 0.079 \\
(50,30) & 35.6 & 15.4 & \sci{3.858}{-7} & 0.333 & 10 & $6.3{+}2$ & \sci{2.943}{-12} & 0.231 & 10 & $6.3{+}2$ & \sci{1.677}{-12} & 0.232 \\
(100,50) & 73.2 & 15.6 & \sci{2.638}{-7} & 2.678 & 20 & $6.7{+}2.1$ & \sci{8.712}{-13} & 2.077 & 20 & $6.7{+}2$ & \sci{2.997}{-12} & 2.086 \\
(120,60) & 66.9 & 15 & \sci{1.292}{-7} & 3.201 & 24 & $6.7{+}2$ & \sci{1.083}{-12} & 2.327 & 24 & $6.7{+}2$ & \sci{5.589}{-13} & 2.336 \\
(150,70) & 81.4 & 15.3 & \sci{1.961}{-7} & 5.477 & 30 & $6.6{+}2$ & \sci{3.335}{-12} & 3.820 & 30 & $6.6{+}2$ & \sci{2.759}{-12} & 3.851 \\
(180,90) & 108.1 & 14.1 & \sci{1.484}{-7} & 12.032 & 36 & $6.5{+}2$ & \sci{6.407}{-13} & 9.762 & 36 & $6.5{+}2$ & \sci{5.083}{-13} & 9.673 \\
\bottomrule
\end{tabular*}
\end{table}

In \cref{tab:box_comparison}, $E_x$ stays below $2.5\times10^{-6}$
for MALM. Yet $\ell$ exceeds the larger budget $3n/10$ at every
size in both sets. MALM+LSNC gives $\ell=n/5$ at either budget
and achieves a smaller error in less time.

MALM alone takes $14.1$--$15.6$ outer iterations. In the two-stage
method, we switch after $4.6$--$6.7$ outer iterations. LSNC then
takes $2.0$--$2.6$ Newton steps.

Including initialization, MALM+LSNC took less time on average than
MALM alone at every size and budget in both sets. At $(n,m)=(180,90)$
in Set~1, the mean active count was $128.3$ for MALM alone and $36$
for MALM+LSNC at either budget. The corresponding mean times were
10.986 seconds and about 6.8 seconds.

\FloatBarrier
\Needspace{18\baselineskip}
\section{Conclusions}\label{sec:conclusions}
When a solution $x^*$ of a sparse nonlinear semidefinite program has
fewer than $s$ nonzero components, there are several ways to complete
its support to $s$ indices. Although different completions lead to
different Newton systems, a strong $\tau$-Lagrangian stationary pair
$Z^*=(x^*,\eps^*,W^*)$ solves the Lagrangian equations for all these
completions. This property allows LSNC to solve only one Newton system
per step without requiring the index set to stabilize.
A further difficulty arises from the semidefinite constraint, as the
Newton matrices can approach a singular limit even for a fixed index
set. We address this difficulty by correcting the spectrum of $g(x)+W$
before selecting the indices. Under RCN and RW-SOC, spectral correction
ensures the uniform boundedness of the inverses of the selected Newton
matrices near $Z^*$, which is essential to the local superlinear
convergence of LSNC. The numerical experiments also illustrate the
benefit of spectral~correction.
In our analysis, the correction radius is chosen to be smaller than the
spectral gap of $g(x^*)+W^*$, which is generally unknown in advance. It
would be interesting to investigate whether the correction radius can
be chosen adaptively from the eigenvalues computed at each iteration
while retaining the local convergence rate.

\section*{Disclosure on AI Use}
We used OpenAI Codex to polish the paper and to assist with writing the code and conducting the numerical experiments. The authors assume responsibility for all content.

\Needspace{5\baselineskip}
\end{document}